\documentclass[11pt]{article}

\usepackage{amsthm,amssymb,amsfonts,amsmath}
\usepackage[numbers, sort&compress]{natbib} 
\usepackage{subfigure, graphicx}
\usepackage{geometry,caption}
\usepackage{tikz}\usetikzlibrary{calc,arrows.meta,decorations.pathreplacing,backgrounds}
\usepackage{setspace}
\usepackage{paralist}
\usepackage{enumitem}
\usepackage[pagebackref=true,colorlinks=true,urlcolor=magenta!60!black,citecolor=green!50!black,linkcolor=red!90!black,bookmarksnumbered=true]{hyperref}
\usepackage{xcolor}
\usepackage{framed}
\usepackage[normalem]{ulem}
\usepackage{stmaryrd} 
\usepackage{silence}

\providecommand{\R}{}
\providecommand{\Z}{}
\providecommand{\N}{}

\renewcommand{\R}{\mathbb{R}}
\renewcommand{\Z}{\mathbb{Z}}
\renewcommand{\N}{{\mathbb N}}

\newcommand{\E}[1]{{\mathbf E}\left[#1\right]}				
\newcommand{\e}{{\mathbf E}}

\newcommand{\p}[1]{{\mathbf P}\left\{#1\right\}}

\newcommand{\I}[1]{{\mathbf 1}_{[#1]}}

\newcommand{\bmid}{\mathrel{\big|}}
\newcommand{\Bmid}{\mathrel{\Big|}}

\newcommand{\inu}{\in_{\mathrm{u}}}

\DeclareMathOperator{\Bin}{Bin}
\DeclareMathOperator{\diam}{diam}
\DeclareMathOperator{\dist}{dist}
\DeclareMathOperator{\unord}{unOrd}
\DeclareMathOperator{\Lab}{L}
\newcommand{\Lmax}{\Lab^\star}

\newcommand\cB{\mathcal B}
\newcommand\cC{\mathcal C}
\newcommand\cD{\mathcal D}
\newcommand\cE{\mathcal E}
\newcommand\cF{\mathcal F}

\newcommand\cH{\mathcal H}

\newcommand\cL{\mathcal L}
\newcommand\cM{\mathcal M}
\newcommand\cN{\mathcal N}

\newcommand\cP{\mathcal P}

\newcommand\cS{\mathcal S}
\newcommand\cT{\mathcal T}
\newcommand\cU{\mathcal U}

\newcommand\cX{\mathcal X}

\newcommand\LT{\mathcal L}

\newcommand{\rc}{\mathrm{c}}
\newcommand{\rA}{\mathrm{A}}
\newcommand{\rD}{\mathrm{D}}
\newcommand{\rV}{\mathrm{V}}

\newcommand{\bA}{\mathbf{A}} 
\newcommand{\ba}{\mathbf{a}} 
\newcommand{\bB}{\mathbf{B}} 
 
\newcommand{\bC}{\mathbf{C}} 
\newcommand{\bc}{\mathbf{c}} 
\newcommand{\bD}{\mathbf{D}} 
\newcommand{\bE}{\mathbf{E}}

\newcommand{\m}{\mathbf{m}}
\newcommand{\bM}{\mathbf{M}}

\newcommand{\bs}{\mathbf{s}} 
\newcommand{\bT}{\mathbf{T}} 
\newcommand{\bt}{\mathbf{t}} 
\newcommand{\bu}{\mathbf{u}} 
\newcommand{\bU}{\mathbf{U}} 
 
\newcommand{\bv}{\mathbf{v}}

\newcommand{\bd}{\mathbf{d}}

\newcommand{\eqdist}{\ensuremath{\stackrel{(\mathrm{d})}{=}}}
\newcommand{\convdist}{\ensuremath{\stackrel{(\mathrm{d})}{\longrightarrow}}}

\newcommand{\eps}{\varepsilon}
\newcommand{\de}{\mathrel{\mathop:}\hspace*{-.6pt}=}

\DeclareRobustCommand{\SkipTocEntry}[5]{} 
\let\oldemph\emph\renewcommand{\emph}[1]{\textcolor{red!80!black}{\oldemph{#1}}}
\newcommand{\Km}{\smash{\rlap{\underline{\hspace{.78em}}}K}}
\newcommand{\Kp}{{\rlap{$\hspace{.13em}\overline{\vphantom{K}\hspace{.78em}}$}K}}

\newtheorem{thm}{Theorem}
\newtheorem{lem}[thm]{Lemma}
\newtheorem{prop}[thm]{Proposition}
\newtheorem{cor}[thm]{Corollary}

\newtheorem{conj}{Conjecture}

\newtheorem*{claim*}{Claim}

\theoremstyle{definition}
\newtheorem{rmk}[thm]{Remark}
\numberwithin{equation}{section}
\numberwithin{thm}{section}

\DeclareMathOperator{\parent}{par}
\DeclareMathOperator{\height}{ht}
\DeclareMathOperator{\weight}{wt}
\DeclareMathOperator{\occ}{Occ}

\hypersetup{bookmarksdepth=3}
\usepackage{contour}
\contourlength{0.6pt}
\makeatletter
\DeclareRobustCommand{\unli}[1]{%
  \texorpdfstring{%
    \underline{\phantom{\smash{#1}}}%
    \llap{\contour{white}{#1}}%
    \llap{#1}%
  }{#1}%
}
\let\orig@paragraph\paragraph
\RenewDocumentCommand{\paragraph}{s o m}{%
  \IfBooleanTF{#1}{%
    \orig@paragraph*{#3}%
  }{%
    \IfNoValueTF{#2}{%
      \orig@paragraph{\unli{#3}}%
    }{%
      \orig@paragraph[#2]{\unli{#3}}%
    }%
  }%
}
\makeatother

\graphicspath{{img/}}
\usepackage{wrapfig}

\title{Diameters of random plane maps}
\author{Louigi Addario-Berry\thanks{Department of Mathematics and Statistics, McGill University.}%
\and %
J\'er\'emie Bettinelli\thanks{LIX, \'Ecole polytechnique, CNRS, Institut Polytechnique de Paris.}%
\and %
Guillem Perarnau\thanks{Departament de Matemàtica Aplicada, Universitat Politècnica de Catalunya.}}

\date{\today{}}

\begin{document}

\maketitle

This work was done during the RandNET project.

\begin{abstract}
We give uniform bounds on the diameter of a uniform random bipartite plane map with~$n$ edges and prescribed face-degree statistics.
Provided that a positive proportion of the faces have degree at least~$4$, the diameter is of order between~$n^{1/4}$ and~$\sqrt n$ with high probability, with constants independent of the prescribed face-degree statistics. Both bounds are tight: the lower bound is the diameter of random quadrangulations and of many other models converging to the Brownian sphere, and the upper bound is that of a random tree (unicellular plane map). Furthermore, when the face degrees are bounded by a value~$D_n$, we refine the upper bound to the order $(D_n\,n)^{1/4}\log^2(n/D_n)$.

We conclude with open problems, including a conjectured~$n^{1/4}$ upper bound for the diameter of dual maps.
\end{abstract}



\section{Introduction}\label{secintro}

\paragraph{Maps.}
The maps considered in the present works are always plane: a \emph{map} is an embedding of a finite connected graph (possibly with loops and multiple edges) into the two-dimensional sphere, considered up to orientation-preserving homeomorphisms of the sphere. The \emph{faces} of the map are the connected components of the complement of the union of the edge set. For a map~$\m$, we denote its vertex-set by~$\rV(\m)$.

All the maps considered are implicitly rooted, which means that one of the oriented edges, called the \emph{root} of the map, is distinguished. A map is \emph{bipartite} if the degrees of its faces are all even. 

A \emph{tree} can be defined as a map with only one face. In this respect, all trees considered here are assumed to be plane and rooted. Trees are central in the present work, and further definitions related to trees will be given in due course, in Section~\ref{secio}.

\paragraph{Degree statistics sequences.}
A \emph{degree statistics sequence} is a sequence $\bd=(d_c)_{c\ge 1}$ of nonnegative integers, with all but finitely many entries equal to zero. For a degree statistics sequence $\bd=(d_c)_{c\ge 1}$, we set
\[|\bd|\de\sum_{c=1}^\infty d_c\qquad\text{ and }\qquad \|\bd\|\de\sum_{c=1}^\infty c\,d_c,\]
and, for $n\in\N$, we let~$\cD_n$ be the set of degree statistics sequences~$\bd$ with $\|\bd\|=n$.

We say that a degree statistics sequence~$\bd$ is \emph{$1$-free} if $d_1=0$.

We let~$\cM_\bd$ denote the set of plane maps with $d_c$ faces of degree~$2c$, for all $c\ge 1$. We also add a term of index~$0$ by setting
\begin{equation}\label{eqd0}
d_0\de\|\bd\|-|\bd|+1.
\end{equation}
Note that maps in~$\cM_\bd$ are necessarily bipartite, have~$|\bd|$ faces, $\|\bd\|$ edges, and, by Euler's formula, $d_0+1$ vertices.

\paragraph{Uniform bounds on the diameter of maps.}
Throughout the paper, $X\inu \cX$ means that~$X$ is a random variable uniformly sampled from the set~$\cX$.

\begin{thm}\label{thm:diam_map}
Fix $\delta \in [0,1)$ and $\eps>0$. Then there exist positive constants~$\Km$, $\Kp$ such that, for all $n\in\N$ and any degree statistics sequence $\bd\in\cD_n$ with $d_1 \le \delta \, n$, if $\bM\inu \cM_\bd$, then it holds that
\begin{align*}
\p{\Km\, n^{1/4} \le \diam(\bM) \le \Kp \sqrt n}	&>1-\eps.
\end{align*}
\end{thm}

This theorem says that, with high probability, the diameter of a random map with any face-degree sequence is always between order $n^{1/4}$ and order~$\sqrt n$. Both bounds on the diameter in the theorem are tight. The lower bound on the diameter is the diameter of many natural models of random plane maps (also possibly with odd degree faces) without faces of ``too large'' degrees, where a convergence to the so-called \emph{Brownian sphere} is known to hold~\cite{LGa13,BeLG13,BeJaMi14,Abr16,ABAl17,Mar18bip,CuLG19,ABAl21}. At the other end of the spectrum, the upper bound is the diameter of a random tree, that is, a map with only one face ($|\bd|=1$).

\begin{rmk}[No gaps in the exponent]
All the range of exponents in $(1/4, 1/2)$ for the diameter can be attained by Boltzmann stable maps, a fundamental class of random bipartite plane maps characterized by heavy-tailed face-degrees. In this regime, the global geometry is dominated by a few ``macroscopic'' faces. Specifically, for $\alpha \in (1, 2)$, Curien, Miermont, and Riera \cite{CuMiRi25} consider a model where the face-degree distribution follows a power law of exponent $\alpha$: the probability that the root face has a degree at least $2c$ is proportional to $c^{-\alpha}$. The results\footnote{In this reference, $n$ rather denotes the number of vertices but, if we further impose that $d_1=0$ (which corresponds to $q_1=0$ there), it is not hard to see that the number~$e$ of edges and~$v$ of vertices are of the same order, namely: $v-1\le e \le 2v$.} of \cite{CuMiRi25} imply that the diameter of such a map is of order $n^{1/2\alpha}$, which indeed yields all the possible exponents in $(1/4, 1/2)$. In particular, \cite{CuMiRi25} establishes the convergence of the rescaled metric space in the Gromov--Hausdorff--Prokhorov topology toward a limiting ``stable map'', that undergoes a phase transition at $\alpha=3/2$.
\end{rmk}

\begin{rmk}[Degree-2 faces]\label{rmk1free}
It is necessary to assume a positive proportion of faces of degrees~$4$ or more since degree-$2$ faces can be suppressed without changing the diameter of the map. In particular, taking $d_1=\|\bd\|=n$ yields a single map of diameter~$1$.

\smallskip
Let us show how to reduce Theorem~\ref{thm:diam_map} to the case without degree-2 faces. Given a sequence $\bd\in\cD_n$ with $d_1\le \delta n$, we set $\bd'\de (0,d_2,d_3,\dots)$, so that $(1-\delta)n\le \|\bd'\|\le n$. Assume that the conclusion of the theorem holds for the $1$-free sequence~$\bd'$. Now, a map $\bM\inu \cM_\bd$ can be sampled from a map $\bM'\inu \cM_{\bd'}$ by choosing (possibly with multiplicity)~$d_1$ of its edges according to a discrete Dirichlet distribution and replacing each of them with a degree-$2$ face. Since $\diam(\bM)=\diam(\bM')$, we obtain the original version of Theorem~\ref{thm:diam_map} up to updating the lower constant~$\Km$ by a multiplicative factor $(1-\delta)^{1/4}$.
\end{rmk}

\paragraph{Refined bound in terms of the maximum face-degree.}
The upper bound on the previous theorem holds even without the condition on degree-$2$ faces. In fact, it can be easily refined if we have a uniform control on the maximum face-degree.

For a degree statistics sequence $\bd$, write $d_{\max}=d_{\max}(\bd)\de \max\{c \ge 1: d_c \ne 0\}$.

\begin{thm}\label{thm:max_face_deg}
For all $\varepsilon>0$, there exists $K>0$ such that, for all $n\in\N$, for any degree statistics sequence $\bd\in\cD_n$, if $\bM\inu \cM_\bd$, then it holds that
\begin{align}\label{eq:max_deg}
\p{\diam(\bM) \le K (n\, d_{\max} )^{1/4}\log^2{(2n/d_{\max})}}&>1-\eps.
\end{align}
\end{thm}

We prove this in Section~\ref{sec:improved_maxdeg}. In particular, if the face-degrees are bounded independently of~$n$, we obtain that the diameter of the map is of order at most $n^{1/4}\log^2(n)$. Surprisingly, this seems not to have been previously observed, though many special cases are known.

\paragraph{A note on notation of constants.}
For simplicity, throughout the paper, we use the letter~$K$ to denote an absolute positive constant whose value may change from statement to statement. The constant~$K$ will always be assumed sufficiently large so that the inequalities in which it appears are valid.

When it is necessary to distinguish between several fixed constants within a single proof, we write $K_1$, $K_2$, etc. Dependence on parameters will also be explicitly indicated within the notation, as in $K(\eps)$ for instance.

\section{Bijective encoding}\label{secbij}

We present here how to bijectively encode a map from~$\cM_\bd$ with a labeled tree. Recall that the maps from~$\cM_\bd$ are all bipartite. Following the presentation of~\cite[Section~2.3]{Mar18sta}, we compose the Bouttier--Di Francesco--Guitter (BDG) bijection \cite{BoDFGu04} (encoding maps with labeled two-type trees) with the Janson--Stefánsson (JS) bijection \cite{JaSt15} (encoding labeled two-type trees with labeled one-type trees).

\subsection{Involved objects}\label{secio}

\paragraph{Trees.}
As mentioned in the introduction, trees are always assumed to be plane and rooted. Given a (plane rooted) tree~$\bt$, recall that its vertex-set is denoted by~$\rV(\bt)$. We denote by $r(\bt)$ its \emph{root vertex}, which we define as the tail of its root. For each vertex $v\in \rV(\bt)$, we denote by~$c_\bt(v)$ the \emph{number of children} of~$v$ in~$\bt$, that is, the degree of~$v$ minus~$1$ if $v\ne r(\bt)$ or the degree of~$v$ if $v= r(\bt)$. A vertex~$v$ is called a \emph{leaf} if it has no children ($c_\bt(v)=0$), and is called a \emph{node} if it has at least one child ($c_\bt(v)\ge 1$). The plane structure uniquely endows the set of children of each node with a left-to-right ordering.

For a degree statistics sequence~$\bd$, we define the set $\cT_{\bd}$ of (plane rooted) trees with~$d_c$ vertices having~$c$ children, for all~$c\ge 0$ (recall the definition~\eqref{eqd0} of~$d_0$). Note that, in contrast with maps, we consider \oldemph{number of children} instead of degree here. Trees from $\cT_{\bd}$ thus have $d_0$ leaves, $|\bd|$ nodes (so $d_0+|\bd|= \|\bd\|+1$ vertices in total) and~$\|\bd\|$ edges.

\paragraph{Labeled bridges and trees.}
A \emph{labeled bridge} of length $c\ge 1$ is an integer sequence of the form $\ba=(a_0,a_1,\dots, a_c)$ with $a_0=a_c=0$ and with $a_i-a_{i-1}\ge -1$ for\footnote{Throughout this work, we use the classical piece of notation $[c]\de \{1,2,\dots,c\}$.} all $i\in [c]$. For $c\ge 1$, we let~$\cB_c$ be the set of labeled bridges of length~$c$. 

\begin{figure}[ht!]
	\centering\hfill\includegraphics[width=5cm]{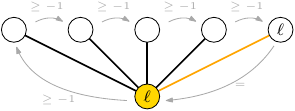}\hfill\includegraphics[width=8cm]{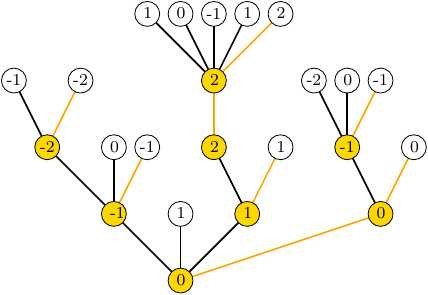}\hfill\strut
	\caption{\textbf{Left.} The labeling rules at a node. The node in consideration and the edge linking it to its last child are in orange. \textbf{Right.} A labeled tree, with the same coloring convention.}
	\label{figlabeltree}
\end{figure}

We define here a \emph{labeled tree} as a pair $(\bt,\lambda)$ where~$\bt$ is a tree and $\lambda\colon \rV(\bt)\to\Z$ is an integer-valued function on its vertices satisfying the following (see Figure~\ref{figlabeltree}).
\begin{itemize}
	\item The label of the root vertex is $\lambda(r(\bt))=0$.
	\item For every node~$u$ with $c=c_{\bt}(u)$ children denoted~$w_1$, \dots, $w_c$ from left to right, we have
	\[\big(\lambda(u)-\lambda(u),\lambda(w_1)-\lambda(u),\lambda(w_2)-\lambda(u),\dots,\lambda(w_c)-\lambda(u)\big)\in \cB_c.\]
	Note that, in particular, the label of every node is equal to that of its rightmost child.
\end{itemize}

For a degree statistics sequence~$\bd$, let $\LT_{\bd}$ be the set of labeled trees $(\bt,\lambda)$ with $\bt\in\cT_\bd$.

\paragraph{Pointed objects.}
For any set~$\cX$ of map-based objects (maps, trees, labeled trees), we let~$\cX^\bullet$ be the set of \emph{pointed} objects from~$\cX$, that is the set of pairs $(x,v^\bullet)$ where $x\in\cX$ and~$v^\bullet$ is a distinguished vertex of~$x$.

A pointed map $(\m,v^\bullet)$ is called \emph{negative} if the head of the root of~$\m$ is strictly closer to~$v^\bullet$ than its tail. Note that, for bipartite maps, since there cannot exist an edge with both extremities at same distance from a given vertex (this would yield an odd length cycle), pointed maps that are \oldemph{not} negative bijectively correspond to negative maps simply by flipping the root, that is, reversing its orientation.

\subsection{Bijection}

The composition of the aforementioned bijections (BDG + JS) yields a bijection~$\Phi$ between~$\LT_\bd$ and the set of \oldemph{negative} pointed maps from~$\cM_\bd$. We now present the composite bijection, and refer the reader to the original works for the proofs. We will mostly use the mapping from tree to map, which we present first. Since this order of presentation is not very classical, we also present the inverse mapping, from map to tree, for self-containment.

\begin{figure}[ht!]
	\centering\includegraphics[width=11cm]{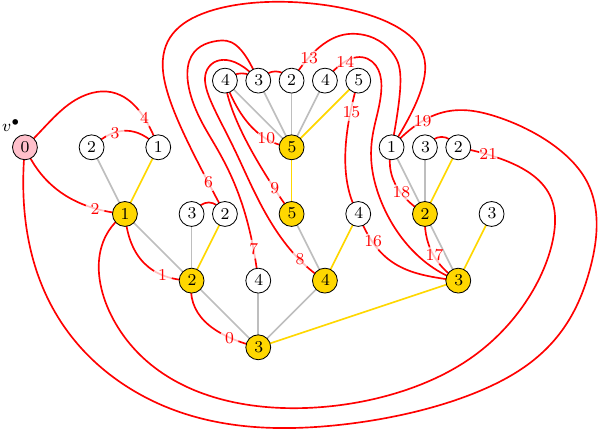}
	\caption{Performing the first stage of the construction on the labeled tree from Figure~\ref{figlabeltree}. The labels have been shifted by~$3$ in order to have minimum~$1$, the vertex~$v^\bullet$ in red has been added, and the $n=22$ new edges have been added. The new edges are drawn in red, while the colors of those from the original tree have been drawn in lighter color shades. Each red number on a map edge indicates the index of the corresponding vertex in DFS order.}
	\label{figbijtm1}
\end{figure}

\begin{figure}[ht!]
	\centering\includegraphics[width=11cm]{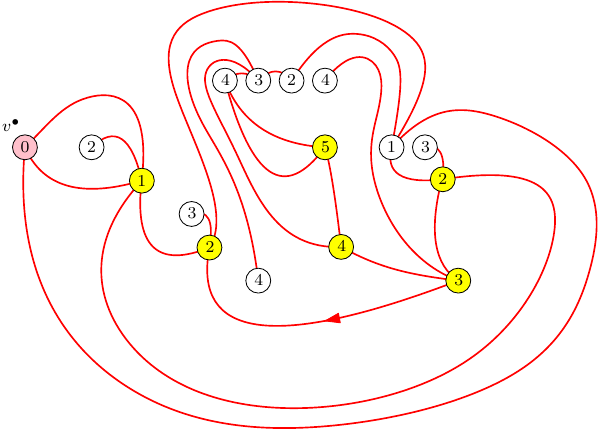}
	\caption{Performing the second stage of the construction. We merge the nodes with their rightmost children by contracting the orange tree edges (the resulting vertices are in yellow). We finally root the map on the map edge with index~$0$ and remove the tree edges.}
	\label{figbijtm2}
\end{figure}

\paragraph{From tree to map [Figures~\ref{figbijtm1} and~\ref{figbijtm2}].}
Starting from a labeled tree $(\bt,\lambda)\in\LT_\bd$, we first shift all its labels by an additive constant in such a way that the minimum label becomes~$1$. We then add, outside of the tree, an extra vertex~$v^\bullet$ to which we assign the label~$0$. Let us denote by~$\tilde\lambda$ the resulting nonnegative labeling function. Letting $n\de \|\bd\|$ denote the number of edges of~$\bt$, we list its vertices in \textbf{depth-first search order}\footnote{We emphasize that, in contrast with Schaeffer-like bijections, we do not use the \emph{contour order} here but the \emph{depth-first search order}.} as $r(\bt)=v_0$, \dots, $v_n$, and extend this ordering periodically by setting $v_{n+1+i} = v_i$ for $i\ge 0$.

We next construct~$n$ new edges, linking, for each $i\in\{0,1,\dots,n-1\}$, the leftmost corner incident to~$v_i$ with its so-called \emph{successor}. The successor of a corner is:
\begin{itemize}
	\item either the leftmost corner incident to~$v_j$ where $j = \min\{s > i : \tilde\lambda(v_s) = \tilde\lambda(v_i) - 1\}$ if $\tilde\lambda(v_i) > 1$;
	\item or~$v^\bullet$ if $\tilde\lambda(v_i) = 1$.
\end{itemize}
This operation is done without ever crossing old or new edges and without ever ``enclosing~$v^\bullet$'' in the sense that~$v^\bullet$ should always lie in the unbounded face of the plane.

Then, we merge every node of~$\bt$ with its rightmost child (by contracting the corresponding edge of~$\bt$) and we remove the remaining edges of~$\bt$. Observe that the rightmost leaf gets merged with its full ancestral lineage and therefore ends up linked to the successor of the root vertex~$r(\bt)$ (this is the reason why we stop at step $i=n-1$ in the above process). This edge, linking~$r(\bt)$ to its successor, is oriented from~$r(\bt)$ towards its successor and is defined as the root of the map~$\m$ resulting from the construction.

Although not completely straightforward to see from the construction, it can be checked that the inherited label of any vertex of the map gives its distance to~$v^\bullet$. As a result, the final outcome of the construction, the pointed map $(\m,v^\bullet)\de\Phi(\bt,\lambda)$, is negative.

\begin{figure}[ht!]
	\centering\includegraphics[width=12cm]{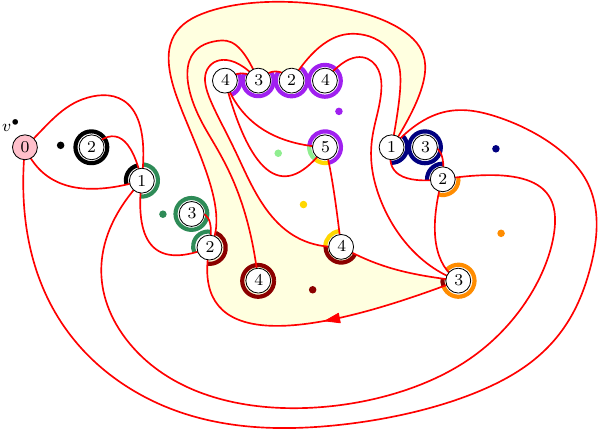}
	\caption{Performing the first stage of the map-to-tree construction on the positive map from Figure~\ref{figbijtm2}. Each unlabeled vertex has a specific color and the corresponding selected corners have a matching color. The face corresponding to the brown color is highlighted.}
	\label{figbijmt1}
\end{figure}

\begin{figure}[ht!]
	\centering
	\includegraphics[width=7cm]{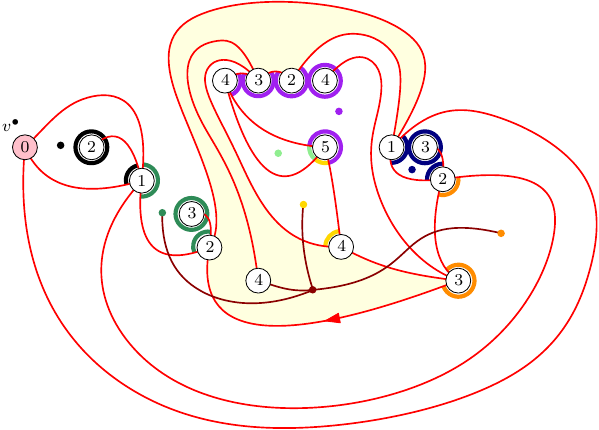}\hfill\includegraphics[width=7cm]{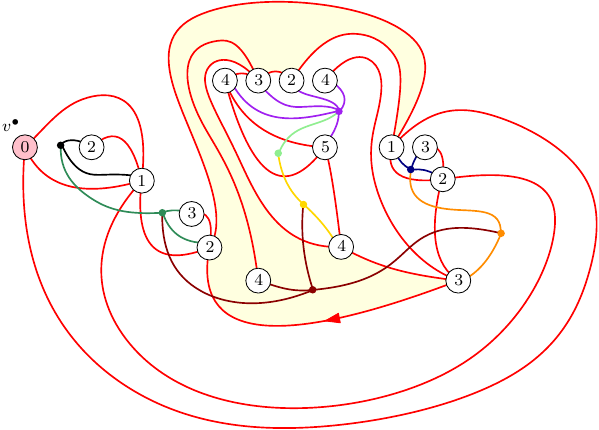}\\[5mm]
	\includegraphics[width=7cm]{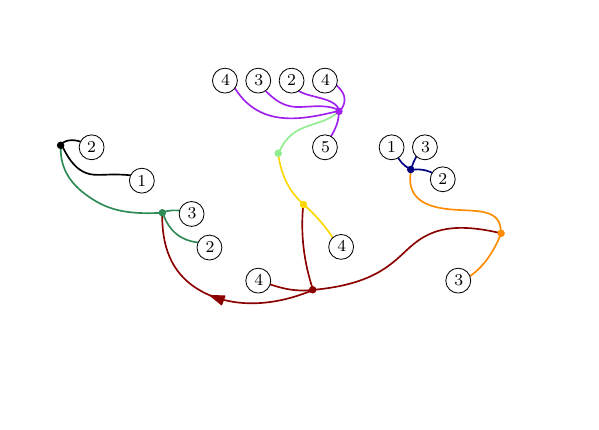}\hfill\includegraphics[width=7cm]{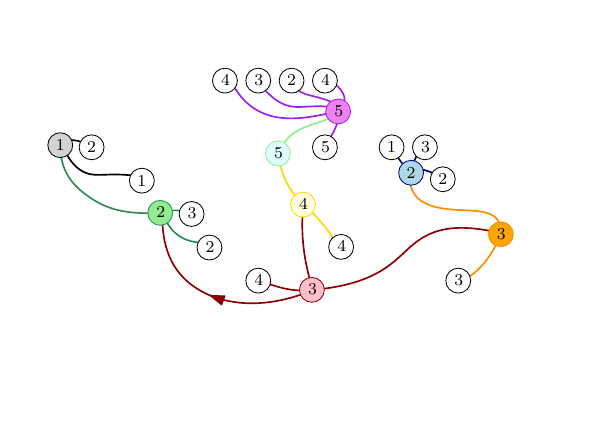}\\[-10mm]	
	\caption{Performing the second stage of the construction. 
	\textbf{Top left.} We link the unlabeled vertex of the highlighted face to the proper selected corners or unlabeled vertices (sea green, yellow and orange). 
	\textbf{Top right.} 
	We proceed iteratively until each face has been considered. 
	\textbf{Bottom left.} We remove the edges of~$\m$ and~$v^\bullet$ and root the resulting tree.
	\textbf{Bottom right.} We assign to each unlabeled vertex the label of its last child. By shifting all the labels by $-3$ we recover the labeled tree from Figure~\ref{figlabeltree}.} 
	\label{figbijmt2}
\end{figure}

\paragraph{From map to tree [Figures~\ref{figbijmt1} and~\ref{figbijmt2}].}
From a negative pointed map $(\m,v^\bullet)\in\cM_\bd$, we first assign to each vertex a label equal to its distance to~$v^\bullet$. Then, in each face of~$\m$, we do the following:
\begin{itemize}
	\item We add an extra vertex (without label), which we call the \emph{unlabeled vertex} of the face.
	\item We turn in clockwise order around the unlabeled vertex\footnote{This means clockwise around the face unless it is the unbounded face of the plane, in which case it means counterclockwise around this face. This case disjunction comes from the plane representation of the map; this does not occur in the spherical representation.} and select each corner such that the following one has smaller label.
\end{itemize}

We then iteratively construct one new edge per selected corner as follows. (The order in which faces are considered is described momentarily.) When considering a face~$f$ of~$\m$, for each selected corner~$c$ in the face~$f$ (say~$c$ incident to a vertex~$v$), we unselect it and link the unlabeled vertex of~$f$ in one of two ways: 
\begin{itemize}
	\item either to~$c$, if~$c$ is the only remaining selected corner incident to~$v$;
	\item or, otherwise, to the unlabeled vertex of the face that contains the subsequent selected corner around~$v$ in clockwise order. In doing so, the edge also has to turn clockwise around~$v$.
\end{itemize}
We start the iterative process with the face lying to the right of the root of~$\m$, and at each step proceed with all the faces whose unlabeled vertices have been linked in the previous step.

This iterative process stops when all the faces of~$\m$ have been considered. Removing the edges of~$\m$ and~$v^\bullet$ yields a tree, which we root as follows. The root vertex is the unlabeled vertex of the face we started with, and its rightmost child is given by the edge corresponding to the selected corner of the face that is incident to the tail of the root of~$\m$ (this corner is selected since $(\m,v^{\bullet})$ is negative).

Finally, we assign to each unlabeled vertex the label of its last child and shift all the labels in such a way that the root vertex of the tree receives label~$0$. We denote by $\Psi(\m,v^\bullet)$ the resulting labeled tree.

\paragraph{Key properties.}
Consider a labeled tree $(\bt,\lambda)\in\LT_\bd$ and the corresponding negative pointed map $(\m,v^\bullet)=\Phi(\bt,\lambda)\in\cM_\bd$. As already mentioned, the degree statistics of~$\bt$ and~$\m$ correspond, but we can actually be more precise.
\begin{itemize}
	\item The tree~$\bt$ and the map~$\m$ have the same number of edges ($\|\bd\|$).
	\item The bijection gives a one-to-one correspondence between the~$d_0$ leaves of~$\bt$ and the vertices of~$\m$ different from~$v^\bullet$. Through this correspondence, the distance in the map from~$v^\bullet$ to a vertex $v\ne v^\bullet$ is given by $\lambda(v)-\min\lambda +1$.
	\item The bijection gives a one-to-one correspondence between the~$|\bd|$ nodes of~$\bt$ and the faces of~$\m$. Through this correspondence, the number of children of a node is half the degree of the corresponding face.
\end{itemize}

\subsection{Diameter of a map and maximum displacement of a labeled tree}

The second item in the above bulleted list in particular the following simple estimate. For a labeled tree $(\bt,\lambda)\in\LT_\bd$, define the width of the range of its labels as
\begin{align}\label{eq:def_lambda_max}
    \Lmax(\bt,\lambda) \de \max\lambda-\min\lambda = \max_{u,v\in \rV(\bt)} |\lambda(v)-\lambda(u)|. 
\end{align}

\begin{prop}\label{prop:diam_vs_maxdipl}
Let $\bM\inu \cM_\bd$ and $(\bT,\Lambda)\inu \LT_\bd$.
Then the following stochastic dominations hold:
\begin{align*}
    \Lmax(\bT,\Lambda) \le \diam(\bM) \le 2\Lmax(\bT,\Lambda)+2.
\end{align*}
\end{prop}

\begin{proof}
Under the above bijection, these bounds actually hold deterministically. Let $(\bt,\lambda)\in\LT_\bd$ and $(\m,v^\bullet)\de\Phi(\bt,\lambda)\in\cM_\bd$. As mentioned earlier, through the one-to-one correspondence between the leaves of~$\bt$ and the vertices of~$\m$ different from~$v^\bullet$, 
the distance in the map from~$v^\bullet$ to any vertex $v\ne v^\bullet$ is $\dist_\m(v,v^\bullet)=\lambda(v)-\min\lambda +1$. So, for any leaf~$v$,
\[\diam(\m) \ge \dist_\m(v,v^\bullet) \ge \lambda(v)-\min\lambda.\]
This yields that $\diam(\m) \ge \Lmax(\bt,\lambda)$ by taking the maximum on the set of leaves, since the label of any node is equal to that of some leaf (namely the tip of the rightmost branch leading from the node).

Next, for $u$, $v\in\rV(\m)\setminus\{v^\bullet\}$,
\begin{align*}
\dist_\m(u,v) & \le \dist_\m(u,v^\bullet) + \dist_\m(v,v^\bullet) = \lambda(u) + \lambda(v) - 2\min\lambda +2 \\
	& \le 2\Lmax(\bt,\lambda)+2,
\end{align*}
and the inequality also clearly holds when $u=v^\bullet$ or $v=v^\bullet$. Taking the maximum over~$u$, $v \in \rV(\m)$, we obtain that $\diam(\m)\le 2\Lmax(\bt,\lambda)+2$.

Recall that pointed maps that are not negative bijectively correspond to negative maps by flipping the root, that is, reversing its orientation. As a result, $\Phi$, which is defined for negative pointed maps, immediately extends into a $1$-to-$2$ mapping between~$\LT_\bd$ and~$\cM_\bd$. Uniform measures on these sets are thus preserved through this extension of~$\Phi$. The result for uniformly sampled objects follows.
\end{proof}

Recalling from Remark~\ref{rmk1free} that it suffices to deal with $1$-free sequences, our main result, Theorem~\ref{thm:diam_map}, is a direct consequence of Proposition~\ref{prop:diam_vs_maxdipl} and the following result.

\begin{thm}\label{thm:lambda_max_tree}
Fix $\eps>0$. Then there exist positive constants~$\Km$, $\Kp$ such that, for all $n\in\N$ and any $1$-free degree statistics sequence $\bd\in\cD_{n}$, if $(\bT,\Lambda)\inu \LT_\bd$, then it holds that
\begin{align*}
\p{\Km\, n^{1/4} \le \Lmax(\bT,\Lambda) \le \Kp \sqrt n}	&>1-\eps.
\end{align*}
\end{thm}

\section{Typical height of a random labeled bridge}\label{sec:height_random_bridge}

\subsection{Setup and convergence}
Let $c\in \N$ and $\bA=(A_0,\dots, A_c)\inu \cB_c$ be a uniform labeled bridge of length $c$. Note that $\E{A_i}=0$ for all $i\in [c]$. A conditioned form of Donsker’s theorem~\cite{DwKa63} implies that
\begin{align}\label{eq:conv_BrBr}
    \left(\frac{A_{\lceil tc\rceil}}{\sqrt{c}},\; 0\le t\le 1\right) \convdist \bB^{\rm{br}}, \qquad \text{ as }c\to \infty,
\end{align}
where $\bB^{\rm{br}}=(B^{\rm{br}}_t,\; 0\le t\le 1)$ is a \emph{standard Brownian bridge}, that is, a centered Gaussian process on $[0,1]$ with covariance function $\E{B^{\rm{br}}_s\,B^{\rm{br}}_t}=s\,(1-t)$ for $0\le s\le t\le 1$ (see e.g.~\cite{ReYo99}). 

Let~$U$ be a uniform random variable on $[0,1]$, independent of everything else, and let 
\begin{equation}\label{defXc}
X_c\de A_{\lceil Uc\rceil}.
\end{equation}
In particular, if $c=1$, then $\bA=(0,0)$ and thus $X_c=0$.

Note that~$X_c$ is symmetric around~$0$, i.e., $X_c\eqdist-X_c$. This can be seen by using the involution $\psi\colon\cB_c\to\cB_c$ that flips a bridge with respect to the lines $y=0$ and $x=c/2$, that is, $\psi(a_0,\dots,a_c)\de(-a_{c},\dots,-a_0)$. Indeed, it holds that $-X_c=A'_{c-\lceil Uc\rceil}$ where $(A'_0,\dots, A'_c)\de\psi(\bA)$ has same law as~$\bA$. Furthermore, $\lceil Uc\rceil$ is uniform on $\{1,\dots,c\}$, whereas $c-\lceil Uc\rceil$ is uniform on $\{0,\dots,c-1\}$, which does not matter since $A_c=0=A'_0$.

Moreover, by~\eqref{eq:conv_BrBr}, it follows that
\begin{equation}\label{cvXc}
\frac{X_c}{\sqrt{c}} \convdist \cN(0,U(1-U)), \qquad \text{ as }c\to \infty.
\end{equation}

\subsection{Subgaussian behavior and concentration}\label{sec:Xc_concentrat}

A random variable~$Y$ is said to have \emph{subgaussian tails} if there exists $K>0$ such that, for any $x\ge 0$,
\[
\p{|Y|\ge x}\le 2\, e^{-K x^2}.    
\]

\begin{lem}\label{subgaussian_tails_X_c}
There exists $K>0$ such that, for any integer $c\ge 1$ and any $x\ge 0$,
\begin{align*}
\p{|X_c|\ge x \sqrt{c}}\le 2\, e^{-K x^2}.
\end{align*}
\end{lem}

\begin{proof}
\newcommand{\trd}[1]{\textcolor{blue!90!black}{#1}}
Let~$\cB'_c$ be the set of labeled bridges $\ba'=(a'_0,a'_1,\dots, a'_{2c})\in \cB_{2c}$ with $a'_{2c-1}=1$, and $|a'_i-a'_{i-1}|=1$ for any $i\in [2c]$. There is a natural bijection $\varphi$ from~$\cB_{c}$ to~$\cB_c'$: given $\ba=(a_0,a_1,\dots, a_c)\in \cB_c$, let $\varphi(\ba)\de\ba'=(a'_0,a'_1,\dots, a'_{2c})\in \cB_c'$ be constructed from~$\ba$ by inserting the $a_{i}-a_{i-1}+1$ terms $a_{i-1}+1$, $a_{i-1}+2$, \dots, $a_{i}+1$ between the elements~$a_{i-1}$ and~$a_i$ in~$\ba$, for every $i\in [c]$. (See Figure~\ref{bridge}.)

\begin{figure}[ht!]
	\centering\includegraphics[width=9cm]{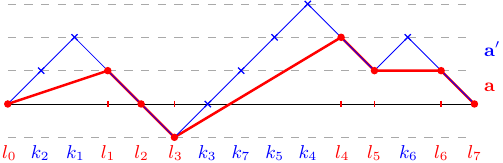}
	\caption{Example of a bridge $\ba=(0,1,0,-1,2,1,1,0)\in\cB_7$ in red, thicker line, and its image $\varphi(\ba)=\ba'=(0,\trd{1,2,\,} 1,0,-1,\trd{0,1,2,3,\,} 2,1,\trd{2,\,} 1,0)$ in blue, thin line. The inserted terms to obtain~$\ba'$ from~$\ba$ are in blue, and represented by crosses in the figure. The indices of~$\ba$ as a subword of~$\ba'$ are $l_0=0$, $l_1=3$, $l_2=4$, $l_3=5$, $l_4=10$, etc.}
	\label{bridge}
\end{figure}

Let $\bA'=(A_0',A_1',\dots, A_{2c}')\inu \cB_c'$ and define $X'_c\de A'_{\lceil 2U'c \rceil}$, where~$U'$ is a uniform random variable on $[0,1]$, independent from~$\bA'$. 

Let~$\cB_c''$ be the set of labeled bridges in~$\cB_{2c}$ where $|a_i''-a_{i-1}''|=1$ for any $i\in [2c]$ (without any condition on the entry of index $2c-1$), and define $X''_c\de A''_{\lceil 2U''c \rceil}$ with $\bA''\inu \cB_c''$ and~$U''$ a uniform random variable on $[0,1]$, independent from all the rest.

By flipping bridges along the line $y=0$ (that is, replacing each value with its opposite), we obtain a $1$-to-$2$ mapping between~$\cB_c'$ and~$\cB_c''$, which leaves~$|X'_c|$ invariant. It follows that
\begin{equation}\label{Xc'Xc''}
|X'_c|\eqdist|X_c''|.
\end{equation}
The distribution of~$X_c''$ can be described as follows. We have an urn with~$c$ white and~$c$ black balls. We extract them one by one, without replacement. Then, $X_c''$ is distributed as the difference between the number of white and black balls after~$N$ extractions, where~$N$ is a discrete uniform random variable on~$[2c]$. Thus, the random variable $Y_c\sim \Bin(N,1/2)-N$ is a dilation of~$X_c''$, which implies that $\E{\phi(X_c'')}\leq \E{\phi(Y_c)}$ for any convex function~$\phi$. In particular, any concentration bound for~$Y_c$ proved by bounding exponential moments also holds for~$X_c''$ (see~\cite{ABD24},\cite[Proposition~20.6]{Ald85}), and thus, by~\eqref{Xc'Xc''}, also for~$X_c'$. Let $Y_c'\sim 2\Bin(2c,1/2)-2c$, so that~$|Y_c|$ is stochastically dominated by~$|Y_c'|$. Since~$|Y_c'|$ can be bounded using Chernoff's inequality, we obtain that, for any $x\ge 0$, 
\begin{align*}
\p{|X_c'|\ge x \sqrt{c}}\le
\p{|Y_c'|\ge x \sqrt{c}}\le 2\, e^{-K x^2},
\end{align*}
for some constant $K>0$.

It only remains to relate~$X_c$ with~$X_c'$.
\begin{claim*}
For every $c\ge 1$, $X_c$ is stochastically dominated by~$X'_c$.
\end{claim*}

Assuming this claim, we conclude by symmetry of~$X_c$: for any $x\ge 0$, 
\begin{align*}
\p{|X_c|\ge x \sqrt{c}} &= 2\, \p{X_c\ge x \sqrt{c}}\le 2\,\p{X_c'\ge x \sqrt{c}} \le 2\,\p{|X_c'|\ge x \sqrt{c}}
\le 4\, e^{-K x^2}.
\end{align*}

\medskip
Let us proceed with the proof of the claim. As $\varphi$ is a bijection between $\cB_{c}$ and $\cB_c'$, it suffices to prove that $X_c$ conditional on $\bA=\ba$ is stochastically dominated by $X'_c$ conditional on $\bA'=\varphi(\ba)$, for every $\ba\in \cB_c$. We do it by constructing a coupling $(Y,Y')$ of the random variables $(X_c\mid \bA=\ba)$ and $(X'_c \mid \bA'=\varphi(\ba))$ such that $Y\le Y'$.

Let us thus fix $\ba=(a_0,a_1,\dots, a_c)\in \cB_c$. By construction, the indices of~$\ba$ as a subword of~$\ba'$ are $0 = l_0 < l_1 <\dots < l_c=2c$, where $l_i=a_i+2i$ for $0 \le i \le c$. Except for $l_0=0$, these are also the indices of the~$c$ down-steps of~$\ba'$. Let us match the $i$-th down-step $(a'_{l_i-1},a'_{l_i})$ with the rightmost preceding up-step $(a'_{k_i-1},a'_{k_i})$, where 
\[k_i\de \begin{cases}
	\max \cS_i\cap [l_i-1]  &\text{ if } \cS_i\cap [l_i-1]\ne\varnothing\\
	\max \cS_i &\text{ otherwise}
\end{cases}\text{, with }
\cS_i\de\{k : a'_{k}=a'_{l_i-1},\,a'_{k-1}=a'_{l_i} \}.\]
It is straightforward to check that $\{k_1,\dots,k_c,l_1,\dots,l_c\}=[2c]$, and that $a_i=a'_{l_i}=a'_{k_i}-1$. Then, letting $(I,J)$ be a random pair with joint law given by
\begin{align*}
    \p{(I,J)=(i,j)} = \begin{cases}
    1/2c & \text{if }j\in\{l_i,k_i\},\\
    0& \text{otherwise},
    \end{cases}
\end{align*}
and setting $(Y,Y')\de(a_{I},a'_{J})$, we obtain a coupling with uniform marginals respectively on~$[c]$ and on~$[2c]$. The stochastic domination $Y\le Y'$ follows from the fact that $a_i\le a'_j$ whenever $\p{(I,J)=(i,j)}>0$.
\end{proof}

Sums of independent random variables with subgaussian tails are known to exhibit subgaussian tails (see e.g.~\cite[Theorem 2.7.3]{Ver18}). Using this, we immediately obtain the following corollary.

\begin{cor}\label{cor:Xc_upper_tail}
There exists $K>0$ such that, for any $h\in \N$ and positive integers~$c_1$, \dots, $c_h$, the following holds. Let $Y_1$, \dots, $Y_h$ be independent random variables with $Y_l\eqdist X_{c_l}$ for every $1\le l \le h$, and let $S_h= Y_1+\dots+Y_h$. Then, for $x\ge 0$, we have
\[
\p{|S_h|\ge x}\le 2 \exp \left(-\frac{K x^2}{\sum_{l=1}^h c_l}\right).
\]
\end{cor}

\subsection{Anticoncentration}

\paragraph{Kesten's anticoncentration bound.}
Kesten~\cite{Kes72} proved the following upper bound on the probability of intervals for a sum of independent random variables.

For a random variable~$Y$ and a constant $L>0$, we define
\begin{align*}
    Q(Y;L) \de \sup_{a\in \R} \p{a\le Y\le a+L}.
\end{align*}
We also define the \emph{symmetrization} of~$Y$ as the random variable $Y^\star\de Y-\hat{Y}$, where~$\hat{Y}$ has same distribution as~$Y$ and is independent from~$Y$. 

\begin{prop}{\cite[Theorem~1]{Kes72}}
There exists $K>0$ such that for any $h\in \N$, $L>0$ and positive integers $k_1$, \dots, $k_h\le 2L$, the following holds. Let $Y_1$, \dots, $Y_h$ be independent random variables and $S_h= Y_1+\dots+Y_h$. Then,
\begin{align}
    Q(Y_1+\dots+Y_h;L)
		&\le \frac{KL \max\limits_{1\le l\le h} Q(Y_l;L)}{\bigg(\sum\limits_{l=1}^h \Big(\e\big[{(Y_l^\star)^2\, \I{|Y_l^\star|\le k_l}}\big]+k_l^2\,\p{|Y_l^\star|> k_l}\Big)\bigg)^{1/2}}\label{eq:Kesten_orig}\\
		&\le KL\bigg(\sum_{l=1}^h \e\big[{(Y_l^\star)^2\, \I{|Y_l^\star|\le k_l}}\big]\bigg)^{-1/2}.\label{eq:Kesten}
\end{align}
\end{prop}

Kesten's bound is~\eqref{eq:Kesten_orig}. We will, however, only need the simplified bound~\eqref{eq:Kesten}, which immediately follows from it.

\paragraph{Application to the sum of $X_c$.}
Let $c\ge 2$ and let~$X_c^\star$ be the symmetrization of~$X_c$. By the symmetry of the Brownian bridge~$\bB^{\rm{br}}$, we obtain from~\eqref{cvXc} that, as $c\to \infty$
\[
\frac{X_c^\star}{\sqrt{c}} \convdist Z \eqdist \cN(0,U(1-U)+U'(1-U')),
\]
where~$U$, $U'$, are independent random variables uniform on~$[0,1]$.

By Fatou's lemma applied to the function $f(x)=x^2\I{|x|\le 1}$, we have that
\begin{align*}
    \liminf_{c\to \infty} \E{\bigg(\frac{X_c^\star}{\sqrt{c}}\bigg)^2 \I{|X_c^\star|\le \sqrt{c}}} \ge  \E{Z^2\I{|Z|\le 1}}.
\end{align*}
Since~$Z$ is absolutely continuous with support in~$\R$, and since $\E{(X_c^\star)^2 \I{|X_c^\star|\le \sqrt c}}>0$ for all $c\ge 2$, this implies the existence of an absolute constant $\eta>0$ such that, for every $c\ge 2$
\begin{align}\label{eq:truncated_second_moment}
    \E{(X_c^\star)^2 \I{|X_c^\star|\le \sqrt c}}\ge \eta\, c.
\end{align}

\begin{cor}\label{cor:Xc_anticoncentration}
There exists $K>0$ such that, for any $h\in \N$ and integers $c_1$, \dots, $c_h\ge 2$, the following holds. Let $Y_1$, \dots, $Y_h$ be independent random variables with $Y_l\eqdist X_{c_l}$ for every $1\le l\le h$, and let $S_h= Y_1+\dots+Y_h$. Then, for $x\ge \max_{1\le l\le h} \sqrt{c_l}$, we have
\[
\p{|S_h|> x}\ge 1-\frac{Kx}{\sqrt{\sum_{l=1}^h c_l}}.
\]
\end{cor}

\begin{proof}
We apply the bound~\eqref{eq:Kesten} to $L=2x$ and $k_l=\sqrt{c_l}\le x\le 2L$. We deduce that there exist $K_1>0$ and $\eta>0$ such that
\begin{align*}
   \p{|S_h|> x} & \ge 1-Q(S_h;2x)
		\ge 1 - \frac{ 2K_1 x}{\sqrt{\sum_{l=1}^h \e\big[{(Y_l^\star)^2\, \I{|Y_l^\star|\le k_l}}\big]}} \\
		& \ge 1-\frac{ 2K_1 x}{\sqrt{\eta \sum_{l=1}^h c_l}}\ge 1-\frac{K x}{\sqrt{\sum_{l=1}^h c_l}},
\end{align*}
where the third inequality follows from~\eqref{eq:truncated_second_moment}.
\end{proof}

\section{Lower bound in  Theorem~\ref{thm:lambda_max_tree}}

\subsection{Weight of a random vertex}\label{sec:weight_random}

Recall the definitions of Section~\ref{secio}, and in particular those of~$\cT_{\bd}$ and~$\cT_{\bd}^{\bullet}$. Since all trees from~$\cT_{\bd}^\bullet$ have the same number ($\|\bd\|+1$) of vertices, sampling $(\bT,V)\inu \cT_\bd^\bullet$ can be performed by first sampling $\bT\inu \cT_\bd$ and then, given~$\bT$, sampling $V\inu \rV(\bT)$.

\paragraph{Height and weight of a vertex.}
For a tree~$\bt$ and a vertex $v\in \rV(\bt)$, the \emph{height} of~$v$ in~$\bt$, denoted by $\height(\bt,v)$ is the graph-distance in~$\bt$ from~$v$ to the root vertex~$r(\bt)$. The \emph{parent} of a vertex $v\neq r(\bt)$ is its successor along the directed $v$-to-$r(\bt)$ path, and is denoted by $\parent_\bt(v)$.

Let us fix $v\in \rV(\bt)$. We set $r_{\height(\bt,v)}\de v$ and recursively define $r_{l-1}\de \parent_\bt(r_{l})$ for $l\in\{\height(\bt,v), \dots, 1\}$. We call the path~$r_0$, \dots, $r_{\height(\bt,v)-1}$ the \emph{ancestral lineage} of~$v$ in~$\bt$. The \emph{weight} of~$v$ in~$\bt$ is defined as 
\begin{equation}\label{defweight}
\weight(\bt,v) \de 1+ \sum_{l=0}^{\height(\bt,v)-1} (c_\bt(r_{l})-1).
\end{equation}
The \emph{weight} of a pointed tree $(\bt,v^\bullet)$ is defined as $\weight(\bt,v^\bullet)$. Note that the weight of a pointed tree $(\bt,v^\bullet)\in\cT_{\bd}^\bullet$ is at most $1+\sum_{c\ge 1} d_c (c-1)=1+\|\bd\|-|\bd|=d_0$.

\paragraph{Sampler for the ancestral lineage of a uniform vertex.}
To control the weight of a uniform random vertex, we use the following sampling procedure described in \cite[Section~2.1]{ABBHK22} for the height and ancestral lineage of a uniform pointed tree from~$\cT_{\bd}^\bullet$ for some fixed~$\bd$. For $c\ge 0$, we denote the number of occurrences of~$c$ in a sequence $(c_1,\dots, c_p)$ of nonnegative integers by
\[\occ_c(c_1,\dots, c_p)\de \big|\{1\le j\le p\,:\, c_j=c\}\big|.\]

We fix a degree statistics sequence $\bd$ and set $n\de\|\bd\|$. A \emph{size-biasing} of~$\bd$ is a random vector $\bC=(C_1,\dots ,C_{n+1})$ whose distribution is given, for any $l\in[n+1]$ and any sequence $(c_1,\dots, c_{n+1})$ such that $\occ_{c}(c_1,\dots,c_{n+1})=d_c$ for all $c\ge 0$, by
\begin{align*}
    \p{C_l=c_l\mid (C_1,\dots,C_{l-1})=(c_1,\dots,c_{l-1})} =
		\frac{c_l \big(d_{c_l}-\occ_{c_l}(c_1,\dots,c_{l-1})\big)}{n-c_1-\dots-c_{l-1}},
\end{align*}
where the fraction is to be interpreted as~$1$ whenever $n=c_1+\dots+c_{l-1}$. This gives a random sequence whose statistics are given by~$\bd$, starting with~$|\bd|$ positive entries and ending with~$d_0$ zeros.

Let~$\bC$ be a size-biasing of~$\bd$, and let $(U_1,\dots, U_{n+1})$ be independent random variables uniform on $[0,1]$, independent of~$\bC$. For $l\in [n+1]$ let
\begin{align*}
    Z_l \de 1 \text{ if } U_l\le \frac{1+\sum_{j=1}^{l-1}(C_{j}-1)}{n+2-l},\qquad Z_l\de 0 \text{ otherwise,}
\end{align*}
and set $M_\bC\de\min\{l\ge 1: Z_l=1\}$. Note that the above ratio is equal to~$1$ whenever $n=C_1+\dots+C_{l-1}$, so that $Z_l=1$ for $l>|\bd|$ and thus $M_\bC\le |\bd|+1$.

\begin{lem}[{\cite[Proposition~2.1 and its proof]{ABBHK22}}]\label{lem:sampler}
Let $(\bT,V)\inu \cT_\bd^\bullet$ and let~$\bC$ be a size-biasing of~$\bd$. Then the height and degrees of the ancestral lineage of~$V$ satisfy that 
\begin{align*}
\Big(\height(\bT,V);\Big(c_{\bT}\big(\parent_{\bT}^{\height(\bT,V)}(V)\big),
	\dots, c_{\bT}\big(\parent_{\bT}^{1}(V)\big)\Big)\Big) \eqdist \big(M_\bC-1;(C_1,\dots,C_{M_\bC-1})\big).
\end{align*}
In particular, this implies that
\begin{align}\label{samplerHW}
\height(\bT,V) \eqdist M_\bC-1 \qquad \text{ and } \qquad \weight(\bT,V) \eqdist 1+\sum_{j=1}^{M_\bC-1} (C_j-1).
\end{align}
\end{lem}

The first distributional identity in the lemma gives us a way to directly sample the height and degrees of the ancestral lineage of~$V$, without sampling $(\bT,V)$ as a whole.

\paragraph{Lower bound on the weight.}
We show that the weight of a uniformly chosen random pointed tree with $1$-free degree statistics sequence~$\bd\in\cD_n$ is at least of order $\sqrt n$.

\begin{lem}\label{lem:boundweight}
For every $1$-free degree statistics sequence~$\bd\in\cD_n$ and $w\ge 1$, it holds that, for $(\bT,V)\inu \cT_\bd^\bullet$,
\begin{align}\label{lowerboundweight}
\p{\weight(\bT,V)>w} \ge\prod_{j=1}^{w} \left(1-\frac{j}{n+2-j}\right).
\end{align}
In particular, for every $\eps\in (0,1)$, there exists $\nu>0$ such that, for all $n\in\N$ and $\bd\in\cD_n$,
\begin{align}\label{unifboundweight}
\p{\weight(\bT,V)\le \nu \sqrt{n}} \le \eps.
\end{align}
\end{lem}

\begin{proof}
This is obtained from the sampler given in Lemma~\ref{lem:sampler}. We first define, for a sequence $\bc=(c_1,\dots, c_{n+1})$ of nonnegative integers and $l\in [n+1]$:
\[w_l(\bc)\de 1+\sum_{j=1}^{l-1} (c_j-1).\]
Now, let~$\bC$ be a size-biasing of~$\bd$. Using the sampler, Equation~\eqref{samplerHW} yields
\begin{equation}\label{eqWwC}
\weight(\bT,V)\eqdist w_{M_\bC}(\bC).
\end{equation}
Let $\bc=(c_1,\dots, c_{n+1})$ be a sequence of nonnegative integers such that $\p{\bC=\bc}>0$. Since~$\bd$ is $1$-free, $c_j\ge 2$ for all $1\le j\le |\bd|$, so that the sequence $(w_l(\bc))_{l=1}^{|\bd|+1}$ is a strictly increasing sequence of positive integers. Moreover, its final value is $w_{|\bd|+1}(\bc)=d_0$, by the identity observed after the definition~\eqref{defweight} of the weight.

For $w\in [d_0-1]$, let $h\in [|\bd|]$ be the unique integer such that $w_{h}(\bc) \le w < w_{h+1}(\bc)$. Then
\begin{align*}
\p{\weight(\bT,V)> w \mid \bC=\bc}\hspace{-20mm}&\\
				&= \p{M_\bC\ge h+1\mid\bC=\bc}	
								&\text{ from~\eqref{eqWwC}}\\
				&=\prod_{l=1}^{h} \left(1-\frac{w_l(\bc)}{n+2-l}\right)\\
				&\ge \prod_{l=1}^{h} \left(1-\frac{w_l(\bc)}{n+2-w_l(\bc)}\right)
								&\text{since $(w_l(\bc))_{l=1}^{h}$ is strictly increasing}\\
				&\ge\prod_{j=1}^{w} \left(1-\frac{j}{n+2-j}\right)
								&\text{since $l\in [h]\mapsto w_l(\bc)\in [w]$ is injective.}
\end{align*}
Since the bound is uniform over~$\bc$, the first bound follows by averaging over~$\bc$.

\bigskip
Using that $x\mapsto 1-\frac{x}{1-x}$ is decreasing and bounded from below by $x\mapsto e^{-2x}$ on $[0,0.3]$ and that $1-e^{-x}\le x$ for all $x$, we obtain that, for any $n\in\N$, any $\bd\in\cD_n$, and any $w\le 0.3(n+2)$,
\[
\p{\weight(\bT,V)\le w}\le 1- \exp\left(-\frac{2 w}{n+2}\right)^w\le \frac{2 w^2}{n+2}.
\]
The second statement then follows by taking $w=\nu \sqrt{n}$ with~$\nu$ small enough.
\end{proof}

\begin{rmk}
The lower bound~\eqref{lowerboundweight} is tight. It is attained for binary trees, which are the trees whose degree statistics sequences is given by $\bd_b=(0,n/2,0,0,\dots)\in\cD_n$, that is, every node has exactly~$2$ children ($n$ has thus to be even). In this case, we observe that a size-biasing of~$\bd_b$ is actually the deterministic sequence $\bD_b=(D_1,\dots,D_{n+1})$ consisting of~$n/2$ times the entry~$2$ followed by~$n/2+1$ times the entry~$0$. Consequently, $w_l(\bD_b)=l$ for $1\le l\le  n/2+1$, so $h=n/2$, and both inequalities in the bound become equalities.
\end{rmk}

\subsection{Label of a random vertex}\label{sec:label_rand_vtx}

For a deterministic labeled tree $(\bt,\lambda)\in \LT_\bd$, a node~$r\in \rV(\bt)$, and a child~$v$ of~$r$, we define the \emph{displacement} between~$r$ and~$v$ as
\begin{align*}
    \delta_{\bt,\lambda}(r,v)\de\lambda(v)-\lambda(r).
\end{align*}

Now for an unlabeled tree $\bt \in \cT_\bd$, we define the (random) \emph{displacement} at a node~$r$ of~$\bt$ as
\begin{equation}\label{eq:def_Delta}
\Delta_{\bt}(r)\de\delta_{\bt,\Lambda}(r,V_r)=\Lambda(V_r)-\Lambda(r),
\end{equation}
where~$\Lambda$ is a uniform (admissible) labeling of~$\rV(\bt)$ and~$V_r$ is a uniform child of~$r$ in~$\bt$. (By convention, we take $\Delta_{\bt}(r):=0$ if $r$ is a leaf.) Note that a uniform labeling of~$\rV(\bt)$ can be obtained by choosing for each node a uniform labeled bridge of the proper size, by setting the label of the root vertex to~$0$, and by adding the label differences given by the bridges along the branches of the tree. 

By the previous considerations, we thus have
\begin{align}\label{eq:dist_Delta}
    \Delta_{\bt}(r)\eqdist X_{c_\bt(r)},
\end{align}
where~$X_c$ is the random variable defined in~\eqref{defXc}. Moreover, by the uniformity of~$\Lambda$, the random variables $\{\Delta_{\bt}(r): \, r\in \rV(\bt)\}$ are mutually independent.

\paragraph{Conditional label of a random vertex.}
For a 1-free degree statistics sequence~$\bd$, and integers $1\le h\le w$, let $\cC_{\bd;h,w}$ be the set of positive integer sequences $\bc=(c_1,\dots,c_h)$ of length $h$ with 
\begin{align*}
     1+\sum_{l=1}^{h} (c_l-1)= w\qquad\text{ and }\quad |\{l\in [h]:\, c_l=c\}|\le d_c,\ \text{ for } i\ge 1.
\end{align*}
For $\bc\in \cC_{\bd;h,w}$, let $\cT^\bullet_{\bd;h,\bc}$ be the set of pointed trees $(\bt,v^\bullet)\in \cT_\bd^\bullet$ with $\height(\bt,v^\bullet)= h$ and
\begin{align*}
    c_{\bt}(r_{l-1})=c_l, \quad \text{for all }1\le l\le h,
\end{align*}
where~$r_0$, \dots, $r_{h-1}$ denotes the ancestral lineage of~$v^\bullet$.

Let $(\bT,\Lambda,V)\inu \LT_\bd^\bullet$. Conditional on $(\bT,V)\in \cT^\bullet_{\bd;h,\bc}$, Equation~\eqref{eq:dist_Delta} yields that
\begin{align}\label{eq:displ_as_a_sum}
	\Lambda(v^\bullet) = \sum_{l=1}^{h} \big(\Lambda(r_l)-\Lambda(r_{l-1}) \big)\eqdist\sum_{l=1}^{h} Y_l,
\end{align}
where $Y_1$, \dots, $Y_h$ are independent and $Y_l\eqdist X_{c_l}$ for $1\le l\le h$. 
Indeed, by the cyclic exchangeability of the vector of displacements between a node and its children, the displacement between a parent and a child in the ancestral lineage of~$v^\bullet$ is the same as the displacement between the parent and a uniformly random child, which justifies the equality in law above.

By $1$-freeness of~$\bd$, $c_l\ge 2$ for $1\le l\le h$. Corollary~\ref{cor:Xc_anticoncentration} and~\eqref{eq:displ_as_a_sum} then yield the existence of a constant~$K$, such that, uniformly over~$h$, $\bc$, and~$\beta$ satisfying $\max_{1\le l\le h} \sqrt{c_l}\le \beta\, n^{1/4}$, 
\begin{align}\label{eq:anticoncentraton_labels}
   \p{|\Lambda(v^\bullet)|> \beta n^{1/4} \bmid (\bT,V)\in \cT^\bullet_{\bd;h,\bc}}  
	& = \p{|S_h|> \beta n^{1/4}} \ge 1-  \frac{ K \beta\, n^{1/4}}{\sqrt{w+h-1}} \notag\\
	& \ge 1- \frac{K \beta\,n^{1/4}}{\sqrt{w}}.
\end{align}

\subsection{Proof of the lower bound in Theorem~\ref{thm:lambda_max_tree}}

Let $\eps>0$ be fixed, and consider a random triple $(\bT,\Lambda,V)\inu \LT_\bd^\bullet$.

\paragraph{Case of a large degree node.}
Let $\alpha>0$, $\beta>0$, $\nu>0$ to be chosen later. We first consider sequences $\bd\in \cD_{n}$  with $d_c\ge 1$ for some $c\ge  \beta^2 \sqrt n$. For $\bt \in \cT_\bd$, let $v\in \rV(\bt)$ be a vertex of degree~$c$ in~$\bt$.

Using that $\Delta_{\bt}(v) \eqdist X_{c}$ by~\eqref{eq:dist_Delta}, and the convergence~\eqref{cvXc}, for $n$ sufficiently large,
\begin{align*}
\p{\Lmax(\bT,\Lambda)\ge \alpha\, n^{1/4}\mid \bT=\bt} \ge \p{|\Delta_{\bT}(v)|\ge 
\nu \sqrt{c}\bmid \bT=\bt} \ge 1-\eps,
\end{align*}
uniformly over $\bt\in \cT_\bd$, provided that~$\nu$ is small enough with respect to~$\eps$ but $\nu\ge\alpha/\beta$.

\paragraph{No large degree nodes.}
Now let~$\bd$ be $1$-free and satisfying that $\max \{c\ge 1: d_c\ge 1\}\le \beta^2 \sqrt{n}$. Fix~$\nu$, sufficiently small with respect to~$\eps$ so that the conclusion of Lemma~\ref{lem:boundweight} holds for~$\eps/2$, that is, if~$\hat{\cT}_\bd^\bullet$ is the set of pairs $(\bt,v^{\bullet})\in \cT_\bd^\bullet$ with $\weight(\bt,v^{\bullet})< \nu \sqrt{n}$,
\begin{align}\label{eq:part_1}
    \p{(\bT,V)\in \hat{\cT}_\bd^\bullet} \le \frac\eps2.
\end{align}

For any $(\bt,v^{\bullet})\in \cT_\bd^\bullet\setminus \hat{\cT}_\bd^\bullet$, observe that any degree~$c$ of a vertex in the ancestral lineage of~$v^\bullet$ satisfies $\sqrt{c}\le \beta\,n^{1/4}$. We fix~$\beta$ small enough (with respect to~$\nu$) and $\alpha\le \nu\beta$, so that, by~\eqref{eq:anticoncentraton_labels}, 
\begin{align}\label{eq:part_2}
\begin{aligned}
    \p{|\Lambda(v^\bullet)|> \alpha n^{1/4} \bmid (\bT,V)\notin \hat{\cT}_\bd^\bullet}
    &\ge
\p{|\Lambda(v^\bullet)|> \beta n^{1/4} \bmid (\bT,V)\notin \hat{\cT}_\bd^\bullet}\\
	&\ge 1- \frac{K{{\beta}}}{\sqrt{\nu}}\ge 1-\frac\eps2,
    \end{aligned}
\end{align}
where we used that $w=\weight(\bT,V)\ge \nu \sqrt{n}$ on the conditioning event.

Recall the definition of the width of the range~$\Lmax$, from~\eqref{eq:def_lambda_max}. Since~$0$ belongs to the range of~$\Lambda$, it holds that $|\Lambda(V)| \le \Lmax(\bT,\Lambda)$. Putting~\eqref{eq:part_1} and~\eqref{eq:part_2} together, we conclude that 
\begin{align*}
    \p{\Lmax(\bT,\Lambda)\ge \alpha n^{1/4}} 
    &\ge \p{|\Lambda(V)| \ge \alpha n^{1/4}\bmid (\bT,V)\notin \hat{\cT}_\bd^\bullet} 
		\,\p{(\bT,V)\notin \hat{\cT}_\bd^\bullet} \\
    &\ge (1-\eps/2)^2 > 1-\eps.
\end{align*}

\section{Upper bound in Theorem~\ref{thm:lambda_max_tree}}

\subsection{Weak upper bound}

We quickly derive a weaker bound on the diameter of a random map using the concentration bounds from Section~\ref{sec:Xc_concentrat} and the sampler introduced in Section~\ref{sec:weight_random}. We state and prove it as a warm-up: its proof is simple and it is a near-optimal version of our main theorem.
 
\begin{prop}\label{prop:weak_UB}
For every $b>0$, there exists $K(b)>0$ such that, for all $n\in\N$ and any $1$-free degree statistics sequence $\bd\in\cD_n$, if $(\bT,\Lambda)\inu \LT_\bd$, then it holds that
\begin{align*}
\p{\Lmax(\bT,\Lambda) \ge K(b) \sqrt{n\log(n)}}	&\le n^{-b}.
\end{align*}
\end{prop}

\begin{proof}
Recall the definitions of Section~\ref{sec:label_rand_vtx} leading to the expression~\eqref{eq:displ_as_a_sum} of the distribution of the label of a random vertex as a sum of independent variables. Consider a 1-free degree statistics sequence~$\bd$, integers $1\le h\le w$, $\bc\in \cC_{\bd;h,w}$, and condition on the event that $(\bT,V)=(\bt,v^\bullet)\in \cT_{\bd;h,\bc}^\bullet$.

Using the concentration inequality in Corollary~\ref{cor:Xc_upper_tail} with~$x \sqrt{n}$ instead of~$x$, there exists~$K_1$ such that
\begin{equation}\label{eq:LDP_label}
\p{|\Lambda(v^\bullet)|\ge x\sqrt{n}\bmid (\bT,V)=(\bt,v^\bullet)} \le 2\exp\left(-\frac{K_1 x^2 n}{w+h-1}\right)\le 2\exp(-K_1 x^2),
\end{equation}
since $w+h-1\le n$. As the bound is uniform over the choice of $h,w$ and $v^\bullet\in \rV(\bt)$, it also holds conditional on $\bT=\bt$, for any $\bt\in \cT_{\bd}$.

Let $(\bT,\Lambda)\inu \LT_\bd$. Recall from~\eqref{eq:def_lambda_max} that $\Lmax(\bT,\Lambda)=\max\Lambda - \min\Lambda$. Applying~\eqref{eq:LDP_label} with the choice $x=K(b)\sqrt{\log(n)}/2$, it holds that
\begin{align*}
\p{\Lmax(\bT,\Lambda) \ge K(b) \sqrt{n\log(n)}\Bmid \bT=\bt} 
	&\le \p{\exists v\in\rV(\bt)\,:\, |\Lambda(v)|\ge x\sqrt{n}\bmid \bT=\bt}\\
	&\le \sum_{v\in \rV(\bt)} \p{|\Lambda(v)|\ge x\sqrt{n}\bmid \bT=\bt} \\
	&= (n+1)\, \p{|\Lambda(v^\bullet)|\ge x\sqrt{n}\bmid (\bT,V)=(\bt,v^\bullet)}\\
	&\le n^{-b},
\end{align*}
uniformly in~$n$ and~$\bt$, provided that $K(b)$ is sufficiently large. The proposition follows.
\end{proof}

\subsection{Line-breaking construction}

From now on, 1-freeness is no longer used, so we work with general degree sequences. In order to access information about the degrees along all branches of the tree, we use an encoding of trees by integer sequences.

\paragraph{Unordered rooted trees.}
A \emph{child sequence} of length $n+1$ is a tuple $\bc=(c_1,\dots,c_{n+1})$ of nonnegative integers with $\sum_{v=1}^{n+1} c_v=n$. Given a child sequence~$\bc$, let $\cT^{\rc}_{\bc}$ be the set of (ordered rooted) trees~$\bt$ with $\rV(\bt)=[n+1]$ and where the vertex~$v$ has~$c_v$ children, for each $v\in [n+1]$. Let $\LT^{\rc}_{\bc}$ be the set of labeled trees $(\bt,\lambda)$ satisfying the same property.

We add the superscript ``${\rc}$'' in order not to confuse those sets with similarly defined sets for degree statistics sequences. For a child sequence~$\bc$, the corresponding degree statistics sequence is $\bd(\bc)=(d_1,d_2,\dots)$, where $d_j=|\{i\in [n+1]:c_i=j\}|$. 

Let finally~$\cU^{\rc}_{\bc}$ denote the set of \textbf{unordered} rooted trees on the vertex set $[n+1]$, where vertex~$v$ has~$c_v$ children, for $v\in [n+1]$. For an unordered rooted tree~$\bu$, we define the height $\height(\bu,v)$ and the parent $\parent_\bu(v)$ analogously to the ordered case. For $\bt\in \cT^{\rc}_{\bc}$, we let $\unord(\bt)\in\cU^{\rc}_{\bc}$ be the unordered rooted tree obtained by ignoring child orderings.

Given a fixed child sequence~$\bc$, a random tree $\bT\inu\cT^{\rc}_{\bc}$ can be sampled from $\bU\inu \cU^{\rc}_{\bc}$ by independently ordering uniformly at random the children of every node.

\paragraph{Line-breaking construction.}
Let~$\bc$ be a fixed child sequence of length $n+1$. We now present the so-called \emph{line-breaking construction} giving a bijection between~$\cU^{\rc}_{\bc}$ and the set~$\cP^{\rc}_\bc$ of permutations of the multiset $\{1^{(c_1)},\dots, (n+1)^{(c_{n+1})}\}$, that is, mappings $[n]\to[n+1]$ taking the value~$v$ exactly~$c_v$ times, for each $v\in[n+1]$. See \cite{FoFu70,ABBRDMM23} for more details.

Through the bijection, the permutation in~$\cP^{\rc}_\bc$ corresponds to the sequence of nodes of the tree, appearing along a certain sequence of branches of the tree that together cover all edges of the tree. We next describe the bijection, which is illustrated in Figure~\ref{bijFF}, in detail.

\begin{figure}[ht!]
\centering
	\begin{tikzpicture}[
		inner/.style={circle, draw, fill=yellow!85!orange, minimum size=7mm, inner sep=0pt, font=\small},
		leaf/.style={circle, draw, minimum size=6.5mm, inner sep=0pt, font=\scriptsize},
		lab/.style={font=\scriptsize, inner sep=2pt},
		line width=0.9pt
		]
		\definecolor{c1}{RGB}{200,30,30}
		\definecolor{c2}{RGB}{30,80,200}
		\definecolor{c3}{RGB}{20,140,60}
		\definecolor{c4}{RGB}{230,130,0}
		\definecolor{c5}{RGB}{140,50,170}
		\definecolor{c6}{RGB}{0,150,160}

		\tikzset{cut/.style={shorten <=2.2mm}}

		\newcommand{\cutarrow}[3]{%
		  \draw[#3, -{Stealth[length=3.2mm]}] ($(#1)!5.5mm!(#2)$) -- ($(#1)!7.5mm!(#2)$);}

		\node[inner] (10) at (0,0)    {10};
		\node[inner] (5)  at (-3.5,2) {5};
		\node[inner] (3)  at (0,2)    {3};
		\node[inner] (8)  at (3.5,2)  {8};
		\node[inner] (4)  at (2.5,4)  {4};

		\node[leaf, draw=c1, fill=c1!30, label={[lab,c1]above:$\ell_1$}] (1)  at (1.5,6)  {1};
		\node[leaf, draw=c2, fill=c2!30, label={[lab,c2]above:$\ell_2$}] (2)  at (-4.5,4) {2};
		\node[leaf, draw=c3, fill=c3!30, label={[lab,c3]above:$\ell_3$}] (6)  at (4.5,4)  {6};
		\node[leaf, draw=c4, fill=c4!30, label={[lab,c4]above:$\ell_4$}] (7)  at (-2.5,4) {7};
		\node[leaf, draw=c5, fill=c5!30, label={[lab,c5]above:$\ell_5$}] (9)  at (0,4)    {9};
		\node[leaf, draw=c6, fill=c6!30, label={[lab,c6]above:$\ell_6$}] (11) at (3.5,6)  {11};

		\draw[c1, cut] (10) -- (8);
		\cutarrow{10}{8}{c1}
		\draw[c1] (8) -- (4);
		\draw[c1, dashed] (4) -- node[lab, left]  {$P_1$} (1);
		\draw[c2, cut] (10) -- (5);
		\cutarrow{10}{5}{c2}
		\draw[c2, dashed] (5) -- node[lab, left]  {$P_2$} (2);
		\draw[c3, dashed, cut] (8) -- node[lab, right] {$P_3$} (6);
		\cutarrow{8}{6}{c3}
		\draw[c4, dashed, cut] (5) -- node[lab, right] {$P_4$} (7);
		\cutarrow{5}{7}{c4}
		\draw[c5, cut] (10) -- (3);
		\cutarrow{10}{3}{c5}
		\draw[c5, dashed] (3) -- node[lab, right] {$P_5$} (9);
		\draw[c6, dashed, cut] (4) -- node[lab, right] {$P_6$} (11);
		\cutarrow{4}{11}{c6}

		\newcommand{\Fe}[1]{%
		  \tikz[baseline=(X.base)]{%
		    \node[inner sep=0pt, outer sep=0pt] (X) {$#1$};
		    \begin{scope}[on background layer]
			 \fill[yellow!70, rounded corners=3.5pt]
			   ([shift={(-1.5pt,-2.2pt)}]X.south west) rectangle
			   ([shift={( 1.5pt, 2.2pt)}]X.north east);
		    \end{scope}
		  }%
		}
		\newcommand{\jj}[2]{\ooalign{$#2$\cr\hidewidth\raisebox{2.8ex}{$\scriptstyle #1$}\hidewidth\cr}}

		\node[anchor=north] (perm) at (0,-0.6)
		  {$\pi=\color{c1}(10,8,4)\color{black}\bullet\color{c2}(10,5)\color{black}\bullet\color{c3}(8)\color{black}\bullet\color{c4}(5)\color{black}\bullet\color{c5}(10,3)\color{black}\bullet\color{c6}(4)\color{black}
		  =(\jj{\color{red}j_0}{\Fe{10}},\Fe{8},\Fe{4},\,\jj{j_1}{10},\,\Fe{5},\,\jj{j_2}{8},\,\jj{j_3}{5},\,\jj{j_4}{10},\,\Fe{3},\,\jj{j_5}{4}\,)\;\jj{\color{red}j_6}{\vphantom{0}}$};
	\end{tikzpicture}

	\caption{The Foata--Fuchs bijection between~$\cU^{\rc}_{\bc}$ and~$\cP^{\rc}_\bc$. In this example, $n=10$, the child sequence is $\bc=(0,0,1,2,2,0,0,2,0,3,0)$, and $\pi=(10,8,4,10,5,8,5,10,3,4)$.\\
	\textbf{Tree to permutation.} The 6 leaves are visited in increasing order: the corresponding path~$P_k$ goes from the already-explored subtree~$R_{k-1}$ (with the convention that~$R_0$ is just the root vertex) to the leaf~$\ell_k$. The arrows marks the locations where each path~$P_k$ leaves~$R_{k-1}$, and the final edge of each path is dashed to symbolize that~$\ell_k$ is excluded from~$P_k$.\\
	 \textbf{Permutation to tree.} The leaves are the elements of $[n+1]$ that do not appear in~$\pi$: in this example, $1<2<6<7<9<11$. The entries of~$\pi$ are highlighted in yellow at their first appearances, and the remaining indices are denoted $j_1<\dots<j_5$, with the addition of $j_0=1$ and $j_6=n+1$ (in red). Cutting~$\pi$ between~$j_{k-1}$ and~$j_k-1$ gives the block~$P_k$, and the tree is obtained iteratively by linking, in order, the vertices of~$P_k$ up to the leaf~$\ell_k$.}
	\label{bijFF}
\end{figure}

We start with an unordered tree $\bu\in \cU^{\rc}_{\bc}$ with root $r$, and let $\ell_1<\dots< \ell_s$ be its leaves. We proceed iteratively by setting $R_0=\{r\}$ and, for each $1\le k\le s$, letting~$P_k$ be the vertices along the path in~$\bu$ from $R_{k-1}$ to~$\ell_k$ (the leaf~$\ell_k$ excluded), and setting $R_k=R_{k-1}\cup P_{k}$. The permutation~$\pi$ is obtained as the concatenation $P_1\bullet \dots \bullet P_s$. 

Let us now consider a permutation $\pi\in \cP^{\rc}_\bc$. In order to construct the unordered rooted tree corresponding to $\pi$ under the bijection, proceed as follows. For every $v\in [n+1]$ with $c_v\ge 1$, let 
\[f_{\pi}(v) \de \min\{t\in [n]: \pi(t)=v\}\]
be the time of the first appearance of the node~$v$ in the sequence given by~$\pi$. Then let $\cF_\pi\de \{f_\pi(v)\colon v\in [n+1],c_v\ge 1\}$ denote the set of these first appearance times. Let $\ell_1<\dots< \ell_s$ denote the elements of~$[n+1]$ not appearing in~$\pi$. Also, let $j_0=1$, and let $j_1<\dots < j_s=n+1$ be the indices in $[n+1]\setminus \cF_{\pi}$.

For $1\le k\le s$, let $P_k$ be the tuple $(\pi(j_{k-1}), \dots , \pi(j_k-1))$. The unordered tree~$\bu$ corresponding to~$\pi$ has vertex set $[n+1]$ and is iteratively constructed by linking the vertices of~$P_k$, in order, and the last one to~$\ell_k$, for $1\le k\le s$. The root is the first vertex of~$P_1$, that is, $\pi(1)$.

\begin{figure}[ht!]
	\centering
	\begin{tikzpicture}[x=8mm,y=8mm, vtx/.style={circle,draw,minimum size=5mm,inner sep=0pt},line width=1pt]
		\foreach \a/\b in {1/3,4/7,8/9,10/12,13/14,15/16,17/18,19/19}{
			\fill[black!15,rounded corners=4pt] (\a-.34,-.34) rectangle (\b+.34,.34);}
		\foreach \t in {1,2,3,5,6,7,9,11,12,14,16,18}{\fill[yellow!70,rounded corners=6pt] (\t-.3,-.32) rectangle (\t+.3,.32);}
		\fill[red!40,rounded corners=6pt] (19-.3,-.32) rectangle (19+.3,.32);
		\foreach \t/\v in {1/14,2/6,3/11,4/6,5/17,6/3,7/9,8/11,9/19,10/3,11/15,12/2,13/9,14/12,15/17,16/5,17/3,18/8,19/2}{
			\node at (\t,0) {$\v$};\node at (\t,-.6) {\scriptsize\textcolor{black!70}{$\t$}};}
		\foreach \v in {12,11,6,5,2,1}{\node[vtx] at (\v,0) {};}
		\foreach \v in {19,10,4}{\node[vtx,dashed,black!60] at (\v,0) {};}
		\foreach \a/\b in {19/12, 10/6, 4/2}{\draw[->,>=stealth,dashed,black!60,line width=1pt]
				(\a,.36) to[out=135,in=45] (\b,.36);}
		\foreach \a/\b in {12/11, 11/10, 6/5, 5/4, 2/1}{\draw[->,>=stealth,line width=1pt]
				(\a,.36) to[out=135,in=45] (\b,.36);}
	\end{tikzpicture}
	\caption{Reading the ancestral lineage off a permutation. As above, first appearances are highlighted in yellow. The ancestral lineage of~$19$ corresponds to the solidly outlined vertices: $(12,11,6,5,2,1)$. To construct it, we consider the rightmost repeat (depicted with a dashed outline) before the current node, then jump (dashed arrow) to its first occurrence and proceed iteratively until we reach the first element of the permutation (the root). The blocks~$P_k$ are outlined in gray.}
	\label{figlineage}
\end{figure}
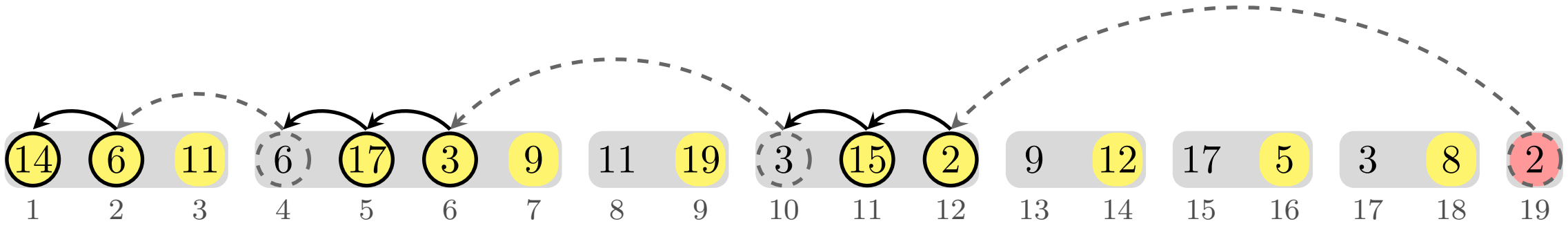

\paragraph{Ancestral lineage.}
This bijection gives a natural way to define the \emph{ancestral lineage} of an index $t\in [n]$ in~$\pi$ as a decreasing sequence of indices in~$[n]$ that contains each $s\in [n]$ such that $s\in \cF_{\pi}$ and~$\pi(s)$ is in the ancestral lineage of~$\pi(t)$ in the corresponding tree. See Figure~\ref{figlineage}. (Note that, whereas in the previous paragraph~$s$ was the number of leaves in~$\bu$, and the number of paths concatenated to form~$\pi$, in the current paragraph it is simply serving as an index.)

For $k\ge 2$, we see that the first element of~$P_k$ does not lie in~$\cF_\pi$ (since it belongs to~$R_{k-1}$): we call such an element a \emph{repeat}. All subsequent elements of~$P_k$ are in~$\cF_\pi$.

\subsection{Repeats along an ancestral lineage}

\begin{framed}
\noindent
From now on, we work in dyadic scale: we partition the interval~$[n]$ into dyadic subintervals: $[n]\subseteq I_0\cup I_1\cup \dots \cup I_q$ with $q=\lceil \log(n+1)\rceil-1$, where $I_j = [2^{j},2^{j+1}-1]$.
\end{framed}
Since there were always constants involved, we did not previously specify which $\log$ we were considering. From now on, we use the convention that $\log= \log_2$.

\begin{figure}[ht!]
	\centering
	\begin{tikzpicture}[x=4mm,y=4mm, vtx/.style={circle,draw,minimum size=3mm,inner sep=0pt},
								vti/.style={circle,minimum size=2.8mm,inner sep=0pt, draw, color=black!40},
								vtr/.style={circle,minimum size=2.8mm,inner sep=0pt, fill=black!30},
								vtf/.style={circle,minimum size=3mm,inner sep=0pt, fill=yellow!70},
								vtt/.style={circle,minimum size=3mm,inner sep=0pt, fill=red!40},
								line width=.6pt]
		\foreach \t in {20,...,28}{\node[vti] at (\t,0) {};}
		\node at (18.6,0) {$\cdots$};
		\foreach \t in {29,...,52}{\node[vtr] at (\t,0) {};}
		\foreach \t in {34,35,36,38,39,40,42,44,45,46,49,51}{\node[vtf] at (\t,0) {};}
		\node[vtt] at (52,0) {};
		\foreach \v in {46,45,44,38,35,34}{\node[vtx] at (\v,0) {};}
		\foreach \v/\t in {52/t,43/\tau(t),37/\tau^2(t),33/\tau^3(t)}{
				\node[vtx,dashed,black!60] at (\v,0) {};\node at (\v,-2) {\scriptsize$\t$};
				\draw[->,>=stealth,black!60,line width=.3pt] (\v,-1.3) to (\v,-.6);}
		\foreach \a/\b in {52/46, 43/38, 37/35}{\draw[->,>=stealth,dashed,black!60,line width=.6pt]
				(\a,.36) to[out=135,in=45] (\b,.36);}
		\draw[>=stealth,dashed,black!60,line width=.6pt] (33,.36) to[out=135,in=0] (28.5,2);
		\foreach \a/\b in {46/45, 45/44, 44/43, 38/37, 35/34, 34/33}{\draw[->,>=stealth,line width=.6pt]
				(\a,.36) to[out=135,in=45] (\b,.36);}
		\node at (29,-2) {\scriptsize$2^{\lfloor \log(t)\rfloor}$};
		\draw[->,>=stealth,black!60,line width=.3pt] (29,-1.3) to (29,-.6);
		\node at (46,-2) {\scriptsize$F(V_t)$};
		\draw[->,>=stealth,black!60,line width=.3pt] (46,-1.3) to (46,-.6);
	\end{tikzpicture}
	\caption{Repeats along the ancestral lineage of~$t$. The first occurrences are again highlighted in yellow and the vertices in the lineage plainly outlined. Here, there are $\sigma(t)=3$ repeats along the ancestral lineage of~$t$ in the same dyadic interval.}
	\label{figsigma}
\end{figure}
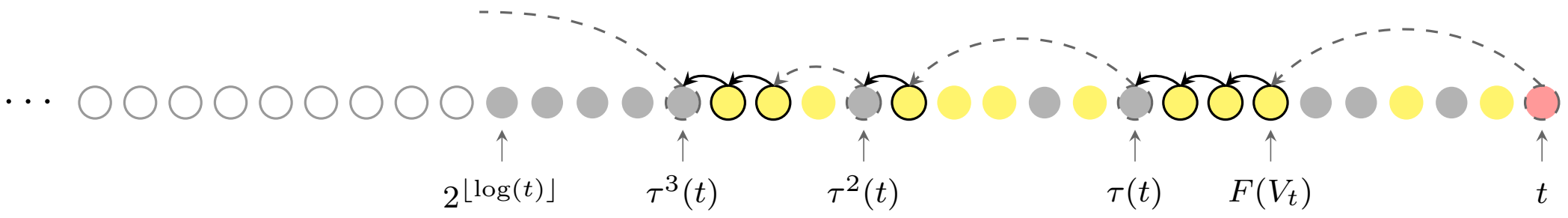

Fix a child sequence~$\bc$ of length $n+1$. Let $\Pi=(V_1,\dots,V_n)\inu \cP^{\rc}_{\bc}$ and consider the random variables $F(v)\de f_{\Pi}(v)$, defined for all $v\in [n+1]$ with $c_v\ge 1$, and the random set $\cF\de \cF_{\Pi}$. For $t\ge 1$, define the random variable
\begin{equation}\label{def:tau}
\tau(t)\de \sup\{1\le s< F(V_t)\,:\, s\notin \cF \} \vee (2^{\lfloor \log(t)\rfloor}-1).
\end{equation}
We also take $\tau(1)\de0$ by convention. Note that, for each $t \ge 0$, $\tau(t)$ is a stopping time with respect to the filtration generated by the sequence of random variables $(V_1,\ldots,V_n)$. From the final remark of the previous section, $\tau(t)$ is the location of the rightmost repeat along the ancestral lineage of~$V_t$ (with~$t$ excluded), provided that this repeat belongs to the same dyadic interval as~$t$; otherwise, $\tau(t)$ is the rightmost point of the previous dyadic interval. See Figure~\ref{figsigma}.

We define the compositions of~$\tau$ by setting $\tau^0(t)\de t$ and $\tau^x(t) \de \tau(\tau^{x-1}(t))$ for all integer $x\ge 1$. We finally let 
\begin{align*}
\sigma(t)\de\sup \Big\{x\ge 0:\tau^x(t)\ge 2^{\lfloor \log(t)\rfloor}\Big\}
\end{align*}
be the number of repeats along the ancestral lineage of~$t$, in the same dyadic interval as~$t$.

\begin{lem}\label{lem:geom_control_tau}
For every $t\in [n]$ and integer $x\ge 1$,
\begin{equation*}
	\p{\sigma(t)\ge x}\le 2^{1-x}.
\end{equation*}
\end{lem}

\begin{proof}
As $\sigma(1)=0$, the statement holds for $t=1$ and we assume that $t\ge 2$. Also, as the statement trivially holds for $x=1$, by induction, it suffices to show that for all $x\ge 1$,
\begin{align}\label{eq:WTS_a}
    \p{\sigma(t)\ge  x+1\mid \sigma(t)\ge x} \le \frac12.
\end{align}

Fix $x\ge 1$ and let $j=\lfloor \log(t)\rfloor\ge 1$, so that $t\in I_j$. We will see the conditioning event, $\{\sigma(t) \ge x\}$, as a disjoint union of conditionings on the ancestral lineage of~$t$ after~$\tau^x(t)$.

On the event $\{\sigma(t)\ge x\}=\{\tau^x(t)\ge 2^j\}$, let $T_y\de\tau^y(t)$ for $0\le y\le x$, and note that $T_y \in I_j$. Recall that $T_0=t$. For $1\le y\le x$, note that~$T_y$ are repeats, and let $K_y\ge1$ be such that $V_{T_{y-1}}$'s first appearance is at position $F(V_{T_{y-1}})=T_y+K_y$. Consequently, for $1\le y\le x$, it holds that $T_y\notin\cF$ whereas $T_y+1$, \dots, $T_y+K_y\in\cF$, and also $V_{T_{y-1}}= V_{T_y+K_y}$.

Fix a set $\cL$ consisting of: integers $t=t_0$, $(t_y,k_y)_{1\le y\le x}$, with $k_y\ge 1$ for $1\le y\le x$, and with $t_1+k_1 \le t$ and $t_y+k_y<t_{y-1}$ for $2\le y \le x$; and, vertices~$v_0$ and~$v_{y,k}$, $1\le y\le x$, $0\le k\le k_y$. Then, writing $s=t_x$, let~$\cE_\cL$ be the event that:
\begin{itemize}
	\item for $1\le y\le x$, $T_y=t_y$ and $K_y=k_y$;
	\item $V_t=v_0$, and $V_{t_y+k}=v_{y,k}$ for all $1\le y\le x$, $0\le k\le k_y$;
	\item $(t_y+k) \in \cF$ for all $1\le y\le x$, $1\le k\le k_y$;
	\item for $1\le y\le x$, $F(V_{t_{y-1}})=t_y+k_y$ (note that this implies $t_y\not \in \cF$ for $1\le y \le x-1$)
	\item $s\notin\cF$.
\end{itemize}
As~$\cL$ ranges over sets of the above form, the events~$\cE_\cL$ are pairwise disjoint and their union is $\{\sigma(t)\ge x\}$. On~$\cE_\cL$, we have $\tau^x(t)=s$, $V_s=v\de v_{x,0}$ and $\tau^{x+1}(t)=\tau(s)$.

The following claim yields~\eqref{eq:WTS_a} by summing over~$\cL$.

\begin{claim*}
If $\p{\cE_\cL}>0$, then $\p{\tau(s)\ge 2^j\mid\cE_\cL}\le\frac12$.
\end{claim*}

To deduce~\eqref{eq:WTS_a} from the claim, we simply write  
\[
\p{\sigma(t)\ge x+1}=\sum_\cL\p{\cE_\cL\cap\big\{\tau(s)\ge 2^j\big\}}\le\frac12\sum_\cL\p{\cE_\cL}=\frac12\,\p{\sigma(t)\ge x}.
\]

\begin{figure}[ht!]
	\centering
	\begin{tikzpicture}[x=4mm,y=4mm, vtx/.style={circle,draw,minimum size=3mm,inner sep=0pt},
								vti/.style={circle,minimum size=2.8mm,inner sep=0pt, draw, color=black!40},
								vtr/.style={circle,minimum size=2.8mm,inner sep=0pt, fill=black!30},
								vtf/.style={circle,minimum size=3mm,inner sep=0pt, fill=yellow!70},
								vtt/.style={circle,minimum size=3mm,inner sep=0pt, fill=red!40},
								line width=.6pt]
		\begin{scope}[on background layer]
			\fill[blue!10,rounded corners=3pt] (23.5,-.6) rectangle (32.5,.6);
		\end{scope}
		\foreach \t in {20,...,32}{\node[vti] at (\t,0) {};}
		\node at (18.6,0) {$\cdots$};
		\foreach \t in {33,...,52}{\node[vtr] at (\t,0) {};}
		\foreach \t in {34,35,36,38,39,40,42,44,45,46,49,51}{\node[vtf] at (\t,0) {};}
		\node[vtt] at (52,0) {};
		\foreach \v in {46,45,44,38,35,34}{\node[vtx] at (\v,0) {};}
		\foreach \v/\t in {52/t_0{=}t,43/t_1,37/t_2,33/t_3{=}s}{
				\node[vtx,dashed,black!60] at (\v,0) {};\node at (\v,-2) {\scriptsize$\t$};
				\draw[->,>=stealth,black!60,line width=.3pt] (\v,-1.3) to (\v,-.6);}
		\foreach \a/\b in {52/46, 43/38, 37/35}{\draw[->,>=stealth,dashed,black!60,line width=.6pt]
				(\a,.36) to[out=135,in=45] (\b,.36);}
		\draw[->,>=stealth,blue,line width=.8pt] (33,.36) to[out=135,in=45] (29,.36);
		\foreach \a/\b in {46/45, 45/44, 44/43, 38/37, 35/34, 34/33}{\draw[->,>=stealth,line width=.6pt]
				(\a,.36) to[out=135,in=45] (\b,.36);}
		\node at (24,-2) {\scriptsize$2^{j}$};
		\draw[->,>=stealth,black!60,line width=.3pt] (24,-1.3) to (24,-.6);
		\node at (46,-2) {\scriptsize$t_1{+}k_1$};
		\draw[->,>=stealth,black!60,line width=.3pt] (46,-1.3) to (46,-.6);
		\node[blue] at (29,-2) {\scriptsize$F(v)$};
		\node[vtf,draw=blue] at (29,0) {};
		\draw[->,>=stealth,blue,line width=.3pt] (29,-1.3) to (29,-.6);
		\draw[blue,line width=.5pt,decorate,decoration={brace,mirror,amplitude=4pt}]
			(23.6,-2.9) -- (32.4,-2.9);
		\node[blue,font=\scriptsize,align=center] at (28,-4.0)
			{$F(v)\ge 2^j$ with pb $\le \frac12$};
		\draw[line width=.5pt,decorate,decoration={brace,mirror,amplitude=4pt}]
			(32.6,-2.9) -- (52.4,-2.9);
		\node[font=\scriptsize,align=center] at (42.5,-4.0)
			{suffix $W$ determines $\cE_\cL$};
	\end{tikzpicture}
	\caption{Proof of the claim with $x=3$. Conditional on~$W$, the first three steps of the lineage of~$t$ are known and the prefix is a uniform multiset of the remaining vertices. The location~$F(v)$ of the first occurrence of~$v$ can only be larger than~$2^j$ if there is an occurrence of~$v$ in the blue area $[2^j,s-1]$.}
	\label{figclaim}
\end{figure}
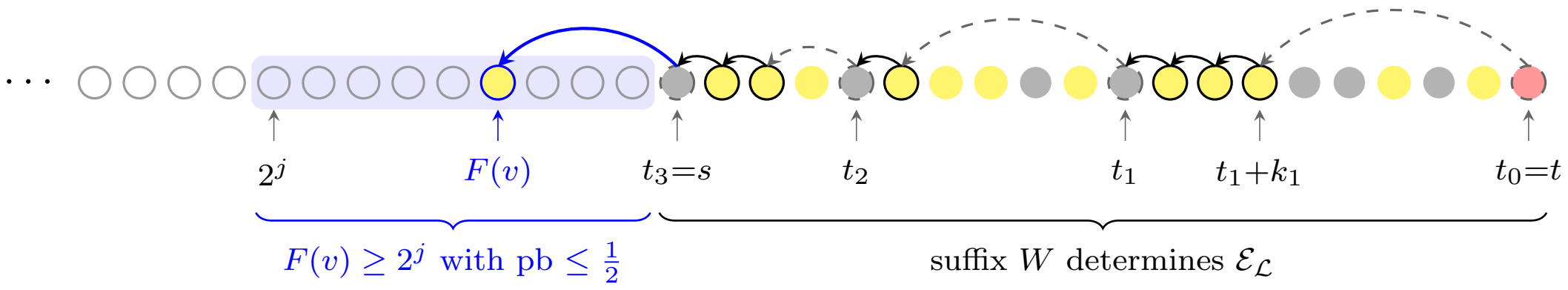

Figure~\ref{figclaim} is provided as a visual aid. Since~$s$ is a repeat of~$v$, $F(v)<s$, and $\tau(s)\ge 2^j$ requires a repeat in $[2^j,F(v)-1]$, so that $F(v)\ge 2^j$ on $\{\tau(s)\ge 2^j\}$. It thus suffices to show that $\p{F(v)\ge 2^j\mid\cE_\cL}\le\frac12$. We now turn to proving the claim.

Crucially, the event~$\cE_\cL$ is measurable with respect to the suffix $W=(V_s,\dots,V_n)$: this is obvious for the first item; for the other ones involving first occurrences, observe that, since the total number of occurrences is given by the child sequence~$\bc$, the data of~$W$ suffices to check whether a time after~$s$ is a first occurrence or a repeat.

Conditionally on $W=w$ for some~$w$ such that $\{W=w\}\subseteq\cE_\cL$, the prefix $(V_1,\dots,V_{s-1})$ is a uniform multiset of the elements not used by~$w$, and~$F(v)$ is the position of the first occurrence of~$v$ in it (which exists on~$\cE_\cL$). If this position is at least~$2^j$, then there is an occurrance of~$v$ at some position in $[2^j,s-1]$, so that
\[
\p{F(v)\ge 2^j\mid W=w}\le
\frac{s-2^j}{s-1}\le\frac{(2^{j+1}-1)-2^j}{2^{j+1}-2}=\frac12 ,
\]
the function $s\mapsto \frac{s-2^j}{s-1}$ being increasing in $s \ge 2^j$. Summing over~$w$ proves the claim.
\end{proof}

\subsection{Vertices by degree along branches}

In order to obtain the upper bound, the idea is to do a union bound but only ``degree by degree'' again in a dyadic scale. We partition the set of \textbf{nodes} (that is, non-leaf vertices) by setting
\[
\rD_i\de \Bigg\{v\in [n+1]\,:\, \bigg\lfloor \frac{n}{2^{i+1}}\bigg\rfloor +1 \le c_v \le \bigg\lfloor \frac{n}{2^i}\bigg\rfloor\Bigg\},\qquad 0\le i \le p\de \big\lfloor \log(n) \big\rfloor.
\]
In particular, $\rD_p$ is the set of nodes with exactly one child; recall that we no longer require it to be empty. Note also that leaves are not considered here.

The goal of this section is to uniformly control the number of vertices from~$\rD_i$ in all branches of the tree. We do so by first controlling their number within each dyadic set~$I_j=[2^{j},2^{j+1}-1]$.

\subsubsection{Count between successive repeats}
In Lemma~\ref{lem:geom_control_tau} we obtained control on the number of repeats along an ancestral lineage; we now focus on what happens between two successive repeats. Recall Figure~\ref{figsigma} and let
\begin{align*}
M_{i}(t) &\de \big|\big\{ s\in \big[\tau(t)+1, F(V_t)\big]\,:\,V_s\in \rD_i \big\}\big|
\end{align*}
be the number of vertices from~$\rD_i$ along the ancestral lineage of~$t$ in the interval $[\tau(t),t]$, that is, between~$F(V_t)$ and the rightmost repeat before it (or the rightmost point of the preceding dyadic interval). Recall that $p:=\lfloor \log(n) \rfloor$ and $q:= \lceil \log(n+1)\rceil -1$.

\begin{lem}\label{lem:geom_control_M}
For $0\le i\le p-1$, $1\le j\le q$, $t\in I_j$ and integer $x\ge 0$, we have
\begin{equation*}
\p{M_{i}(t)\ge x}\le e^{-x\, 2^{j-i-3}}.
\end{equation*}
\end{lem}

\begin{proof}
Let $\kappa\de 2^{j-i-3}$. Since the statement is obvious for $x=0$, by induction, it suffices to prove that, for every $x\ge0$,
\begin{equation}\label{eq:SLDS}
\p{M_i(t)\ge x+1}\le e^{-\kappa}\,\p{M_i(t)\ge x}.
\end{equation}
We thus fix $x\ge 0$. 

\medskip\noindent\unli{\oldemph{First-appearance estimate.}}\quad
Let $v\in\rD_i$, $r\ge 2^j$, and~$\Pi'$ be a uniform multiset of $n'\le n$ integers containing exactly $c_v-1$ copies of~$v$. Then
\begin{equation}\label{eq:star}
\p{v\text{ does not appear among the first }r-1\text{ entries of }\Pi'}\le e^{-\kappa}.
\end{equation}
Indeed, choosing the position in~$\Pi'$ of the elements with vertex-label~$v$ in the interval $[r,n']$ yields that this probability is
\begin{align*}
\prod_{k=0}^{c_v-2}\Big(1-\frac{r-1}{n'-k}\Big)&\le\Big(1-\frac{r-1}{n}\Big)^{c_v-1}
	\le \Big(e^{-(r-1)/n}\Big)^{c_v-1}
	\le \exp\bigg(-\frac{2^{j-1}}{2^{i+2}}\bigg)=e^{-\kappa},
\end{align*}
since $r-1\ge 2^{j-1}$ and $c_v-1 \ge \lfloor n/2^{i+1}\rfloor \ge n/2^{i+2}$, the last inequality holding because $i\le p-1$.

\medskip\noindent\unli{\oldemph{Conditioning on the locations of the vertices in~$\rD_i$.}}\quad
See Figure~\ref{fig:conditioning_Di} for an illustration of what follows. We set $T_0\de F(V_t)+1$ and, inductively, let
\begin{equation*}
T_y\de \sup\{1\le s< T_{y-1}\,:\, V_s\in\rD_i\} \vee (2^j-1),\qquad y\ge1.
\end{equation*}
In particular, $\{M_i(t)\ge y\}=\{T_y>\tau(t)\}$.

For $\bs=(u,t_1,\dots,t_{x+1})$ such that $t\ge u\ge t_1>\dots>t_{x+1}\ge 2^j$, we consider the event
\[
\cH_\bs\de\{F(V_t)=u,\, T_1=t_1,\,\dots,\, T_{x+1}=t_{x+1}\}.
\]
Since $t \in I_j$ we have $\tau(t)\ge (2^{\lfloor \log(t)\rfloor}-1)= 2^j-1$, so $\{M_i(t)\ge x+1\}=\{T_{x+1}>\tau(t)\}\subseteq\{T_{x+1}\ge 2^j\}=\bigsqcup_\bs \cH_\bs$. As a result,
\begin{equation}\label{condHs}
\p{M_i(t)\ge x+1}=\sum_{\bs}\p{\strut\cH_\bs\cap\{\tau(t)<t_{x+1}\}}.
\end{equation}

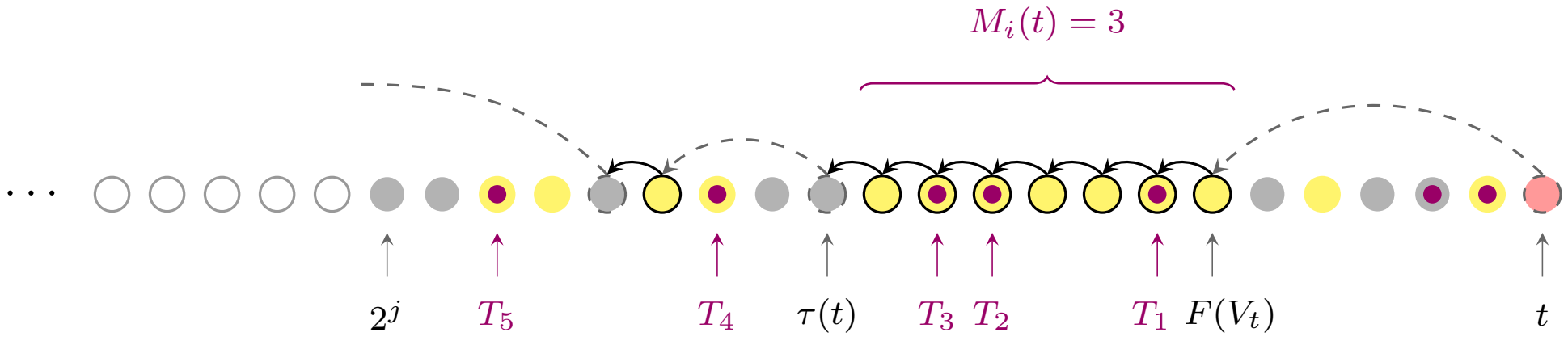
\begin{figure}[ht!]
	\centering
	\begin{tikzpicture}[x=4.5mm,y=4.5mm, vtx/.style={circle,draw,minimum size=3mm,inner sep=0pt},
								vti/.style={circle,minimum size=2.8mm,inner sep=0pt, draw, color=black!40},
								vtr/.style={circle,minimum size=2.8mm,inner sep=0pt, fill=black!30},
								vtf/.style={circle,minimum size=3mm,inner sep=0pt, fill=yellow!70},
								vtt/.style={circle,minimum size=3mm,inner sep=0pt, fill=red!40},
								vtd/.style={circle,minimum size=1.5mm,inner sep=0pt, fill=red!60!blue},
								line width=.6pt]
		\foreach \t in {26,...,30}{\node[vti] at (\t,0) {};}
		\node at (24.6,0) {$\cdots$};
		\foreach \t in {31,...,52}{\node[vtr] at (\t,0) {};}
		\foreach \t in {33,34,36,37,40,41,42,43,44,45,46,48,51}{\node[vtf] at (\t,0) {};}
		\node[vtt] at (52,0) {};
		\foreach \v in {46,45,44,43,42,41,40,36}{\node[vtx] at (\v,0) {};}
		\foreach \v in {52,39,35}{\node[vtx,dashed,black!60] at (\v,0) {};}
		\foreach \v in {51,50,45,42,41,37,33}{\node[vtd] at (\v,0) {};}
		\foreach \a/\b in {52/46, 39/36}{\draw[->,>=stealth,dashed,black!60,line width=.6pt]
				(\a,.36) to[out=135,in=45] (\b,.36);}
		\draw[>=stealth,dashed,black!60,line width=.6pt] (35,.36) to[out=135,in=0] (30.5,2);
		\foreach \a/\b in {46/45, 45/44, 44/43, 43/42, 42/41, 41/40, 40/39, 36/35}{
			\draw[->,>=stealth,line width=.6pt] (\a,.36) to[out=135,in=45] (\b,.36);}
		\foreach \v/\t in {52/t,46/\quad F(V_t),39/\tau(t),31/2^{j}}{
			\node at (\v,-2.2) {\scriptsize$\t$};
			\draw[->,>=stealth,black!60,line width=.3pt] (\v,-1.5) to (\v,-.7);}
		\foreach \v/\t in {45/T_1\ ,42/T_2,41/T_3,37/T_4,33/T_5}{
			\node[red!60!blue] at (\v,-2.2) {\scriptsize$\t$};
			\draw[->,>=stealth,red!60!blue,line width=.3pt] (\v,-1.5) to (\v,-.7);}
		\draw[red!60!blue,line width=.5pt,decorate,decoration={brace,amplitude=3pt}] (39.6,1.9) -- (46.4,1.9);
		\node[red!60!blue,font=\scriptsize] at (43,3.1) {$M_i(t)=3$};
	\end{tikzpicture}
	\caption{Starting from $T_0=F(V_t)+1$, the $T_y$ are the successive positions of vertices from~$\rD_i$ (depicted by purple dots) read from right to left. $M_i(t)$ counts those appearing at the right of~$\tau(t)$, thus on the lineage of~$t$.}
	\label{fig:conditioning_Di}
\end{figure}

\medskip\noindent\unli{\oldemph{Case $x>0$}.}\quad 
For the moment, we focus on tuples with $F(V_t)=u>t_{x+1}$. Conditional on $F(V_t)=u$, we have $\{\tau(t)\le r\}$ if and only if $[r+1,u]\subseteq\cF$. The event $\cH_\bs\cap\{\tau(t)\le r\}$ is thus the disjoint union, over sequences $\bv=(v_{r},\dots,v_u)$ such that $v_\ell\in\rD_i$ if and only if $\ell\in\{t_1,t_2,\dots,t_{x+1}\}$, of the events
\[
\cE_{\bv}\de\big\{V_r=v_r,\,V_{r+1}=v_{r+1},\,\dots,\,V_{u}=v_u=V_t,\, [r+1,u]\subseteq\cF\big\}
\]
and, on any such event~$\cE_{\bv}$, $\tau(t)<r$ if and only if $r\in\cF$. Note that~$\cE_{\bv}$ is empty unless~$v_{r+1}$, \dots, $v_u$ are pairwise distinct, and $\cE_{\bv}\cap\{\tau(t)<r\}$ is empty unless $v_r\notin\{v_{r+1},\dots,v_u\}$.

Now the event~$\cE_{\bv}$ can be further partitioned into events specifying the locations of the occurrences of all copies of~$v_{r+1}$, \dots, $v_u$, all in~$[r+1,n]$. On each such event, the remaining entries, which include those on $[1,r-1]$, form a uniform multiset obtained from the original multiset by deleting all copies of $v_{r+1}$, \dots, $v_u$ and one copy of~$v_r$. So, conditionally on~$\cE_{\bv}$, the prefix $(V_1,\dots,V_{r-1})$ is distributed as the first $r-1$ entries of a uniform multiset~$\Pi'$ having $n'\le n$ elements and $c_{v_r}-1$ copies of $v_r$. On~$\cE_{\bv}$, for $r= t_{x+1}$ we have $v_r\in\rD_i$ so that~\eqref{eq:star} gives $\p{r\in\cF\mid\cE_{\bv}}\le e^{-\kappa}$. Summing over~$\cE_{\bv}$,
\begin{align}
\p{\cH_\bs\cap\{\tau(t)<t_{x+1}\}}&\le e^{-\kappa}\,\p{\cH_\bs\cap\{\tau(t)\le t_{x+1}\}}\notag\\
							&\le e^{-\kappa}\,\p{\cH_\bs\cap\{M_i(t)\ge x\}},\label{eq:xpos}
\end{align}
since, on~$\cH_\bs$, we have $\{M_i(t)\ge x\}=\{\tau(t)<t_x\}\supseteq\{\tau(t)\le t_{x+1}\}$. As $x\ge1$, the preceding bound holds for every tuple~$\bs$ appearing in~\eqref{condHs} since they all satisfy the assumption $u>t_{x+1}$. Summing over~$\bs$ then yields~\eqref{eq:SLDS}.

\medskip\noindent\unli{\oldemph{Special case $x=0$.}}\quad
In this case, the assumption $u>t_{x+1}$ does not necessarily hold, but to have $F(V_t)=t_1=u$ we must have $V_t \in \rD_i$. Summing~\eqref{eq:xpos} over tuples~$\bs$ with $u>t_1$ gives
\[
\p{\strut\{M_i(t)\ge1\} \cap \{V_t\notin\rD_i\}}\le e^{-\kappa}\,\p{V_t\notin\rD_i}.
\]

Next, on the event $\{V_t\in\rD_i\}$, it holds that $M_i(t)\ge1$ if and only if $F(V_t)\ge 2^j$. Using~\eqref{eq:star} with $r=2^j$,
\[
\p{M_i(t)\ge1\bmid V_t\in\rD_i}\le e^{-\kappa}.
\]
Summing over all tuples~$\bs$, we obtain
\[
\p{M_i(t)\ge1}\le e^{-\kappa}\,\p{V_t\notin\rD_i}+e^{-\kappa}\,\p{V_t\in\rD_i}=e^{-\kappa},
\]
which is~\eqref{eq:SLDS} for $x=0$.
\end{proof}

\subsubsection{Count along all branches}
Let
\begin{align*}
N_{i}(t) &\de \sum_{x=0}^{\sigma(t)} M_{i}\big(\tau^x(t)\big)
\end{align*}
be the number of vertices from~$\rD_i$ along the lineage of~$t$ in~$I_j$, where $j$ is such that $t\in I_j$ as above. We also set
\[
N_{i,j}\de\max_{t\in I_j} N_{i}(t)\qquad\text{ and }\qquad
N_i\de\min\bigg\{\sum_{j=0}^q N_{i,j},\, |\rD_i|\bigg\}.
\]
Decomposing lineages along the dyadic scales, $N_i$ is an upper bound on the number of vertices from~$\rD_i$ along any lineage of~$\Pi$. 

\begin{lem}\label{lem:bound_Ni}
For every $\eps>0$, there exists $K(\eps)$ such that
\[
\p{\exists\, i\in[p-1],\ N_i\ge K(\eps)\,i^2\,2^{i/2}}\le\eps.
\]
\end{lem}

\begin{proof}
Fix $1\le i\le p-1$ and $1\le j\le q$. By Lemma~\ref{lem:geom_control_M} with $x=16\,j\,2^{i-j}$, we have $\p{M_i(s)\ge16\,j\,2^{i-j}}\le e^{-2j}$ for every $s\in I_j$. A union bound over the~$2^j$ points of~$I_j$ gives
\[
\p{\max_{s\in I_j}M_i(s)\ge 16\,j\,2^{i-j}}\le 2^j e^{-2j}< 2^{-j}.
\]
Now, using Lemma~\ref{lem:geom_control_tau}, we have $\p{\sigma(t)\ge 2j}\le2^{1-2j}$ for each $t\in I_j$, and a union bound over $t\in I_j$ implies that
\[
\p{\max_{t\in I_j}\sigma(t)\ge 2j}\le 2^{1-j}.
\]

Outside the two events above, $\max_{s\in I_j}M_i(s)<16\,j\,2^{i-j}$ and $\sigma(t)+1\le 2j$ for all $t\in I_j$. Since $N_i(t)\le(\sigma(t)+1)\max_{s\in I_j}M_i(s)$, these bounds together imply that $N_{i,j}<32\,j^2\,2^{i-j}$. Summing up, we obtain that 
\begin{equation}\label{eq:Nij}
\p{\strut N_{i,j}\ge 32\,j^2\,2^{i-j}}\le 2^{-j}+2^{1-j}=3\times 2^{-j}.
\end{equation}

\medskip
For summing over scales, we first single out small ones: $0\le j \le j_0\de \lceil i/2\rceil$. Using that $N_{i,j}\le|I_j|=2^j$,
\[
\sum_{j=0}^{j_0} N_{i,j} < 2^{j_0+1} \le 3\times 2^{i/2}.
\]
For the large scales, a union bound with~\eqref{eq:Nij} gives that $N_{i,j}<32\,j^2\,2^{i-j}$ for all $j_0<j\le q$ with probability at least $1-\sum_{j>j_0}3\times 2^{-j}\ge1-3\times 2^{-i/2}$. On this event, 
\[
N_i\le\sum_{j=0}^q N_{i,j} \le 3\times 2^{i/2} + \sum_{j=j_0+1}^q N_{i,j}
	\le 3\times 2^{i/2} + 32\times 2^{i}\sum_{j>j_0}j^2\,2^{-j}< K\,i^2\,2^{i/2}
\]
for some constant~$K>0$.

\medskip
Let $\eps>0$. Since the series of $(2^{-i/2})_{i\ge 1}$ is summable, combining the previous inequality with a union bound yields the existence of an index~$i_0$ such that 
\[
\p{\bigcup_{i=i_0}^{p-1}\Big\{N_i\ge K\,i^2\,2^{i/2}\Big\}}\le\eps.
\]
Moreover, since $c_v>n/2^{i+1}$ for any $v\in\rD_i$, we have the deterministic bound
\[
N_i\le |\rD_i|\le 2^{i+2}< K\,i^2\,2^{i/2}
\]
for all $1\le i<i_0$, provided that $K> 2^{i_0/2+2}$. This completes the proof.
\end{proof}

\subsection{Proof of the upper bound}

\subsubsection{Displacement at a single vertex}

Recall that~$\cU^{\rc}$ is the set of unordered rooted trees where~$v$ has~$c_v$ children for $v \in [n+1]$. For $\bu\in\cU^{\rc}_\bc$ and $v\in[n+1]$, let
\[
\Lambda_\bu(v)\de\frac1{z_\bc}\sum_{\substack{\bt\in\cT^{\rc}_\bc\\ \unord(\bt)=\bu}}\Lambda_\bt(v),
\]
where~$\Lambda_\bt$ is a uniformly chosen random labeling on~$\bt$ and $z_\bc\de|\cT^{\rc}_\bc|/|\cU^{\rc}_\bc|=\prod_{v\in[n+1]} (c_v)!$ is the number of orderings of~$\bu$.

Recall from~\eqref{eq:def_Delta} that $\Delta_\bu(r)\de\Lambda_\bu(V_{r})-\Lambda_\bu(r)$ with~$V_r$ a uniform random child of~$r$ in~$\bu$ when~$r$ is a node, and $\Delta_\bu(r)\de 0$ when~$r$ is a leaf, and where the random children~$V_r$ are mutually independent as~$r$ ranges over nodes of~$\bu$.
Averaging over the orderings of children of a node, jointly for all nodes~$r$ and all vertices~$v$ of~$\bu$ such that $r=\parent_\bu(v)$,  we have
\begin{equation}\label{eq:SJAD}
    \Lambda_\bu(v)-\Lambda_\bu(r)\eqdist\Delta_\bu(r).
\end{equation}
The previous equation can also be deduced from the cyclic exchangeability of the bridges.

The next proposition gives a uniform bound on the maximum displacement at each vertex, which depends on its number of children. The constant~$K(\eps)$ in the proposition should be understood to be independent of~$n$.

\begin{prop}\label{prop:unif_bound_displ_degree}
For every $\eps>0$, there exists $K(\eps)$ such that, for any $\bu\in\cU^{\rc}_\bc$,
\begin{align*}
    \p{\exists v\in[n+1],\ |\Delta_\bu(v)|> K(\eps) \sqrt{c_v\log\Big(\frac{2n}{c_v}\Big)}}\le \eps.
\end{align*}
\end{prop}

\begin{proof}
A leaf~$v$ satisfies $\Delta_\bu(v)=0$, so we only consider~$v$ with $c_v\ge 1$. Recall that~$\Delta_\bu(v)$ has the law of the random variable~$X_{c_v}$ defined in Section~\ref{sec:height_random_bridge}, and that Lemma~\ref{subgaussian_tails_X_c} gives an absolute constant $K_2>0$ such that $\p{|X_c|\ge x}\le2e^{-K_2x^2/c}$ for all $c\ge1$ and $x\ge0$.

Hence, for $K>0$, $0\le i\le p$ and $v\in \rD_i$,
\begin{align*}
	\p{|\Delta_{\bu}(v)| > K\sqrt{c_v\log(2n/c_v)}}
	&\le 2\,e^{-K_2 K^2 \log(2n/c_v)}
	=2\Big(\frac{c_v}{2n}\Big)^{K_2 K^2 \log(e)}\\
	&\le 2^{1-(i+1)K_2 K^2 \log(e)},
\end{align*}
the last inequality holding since $c_v \le 2^{-i}n$ by the definition of~$\rD_i$. Since $|\rD_i|<2^{i+1}$, the expected number of vertices not satisfying the above bound is at most
\[
\sum_{i\ge0}2^{i+2-(i+1)K_2 K^2 \log(e)} \le \eps
\]
for $K$ sufficiently large. The proposition follows from Markov's inequality.
\end{proof}

\subsubsection{Splitting by degrees along lineages}

Let us fix $v\in[n+1]$. We split the label $\Lambda_\bu(v)$ into smaller contributions depending on the degrees of the vertices along the ancestral lineage of~$v$. Let $h=\height(\bu,v)$ and let~$r(\bu)=r_0$, \dots, $r_{h}=v$ denote the ancestral lineage of~$v$. Using the partition of the nodes into~$\rD_0$, \dots, $\rD_p$, we group the vertices of the ancestral lineage, setting
\[
\rA_i(\bu,v)\de \rD_i\cap \{r_0,\dots, r_{h}\},\qquad
	\Lambda^{i}_\bu(v) \de \sum_{r\in \rA_i(\bu,v)} \Delta_\bu(r).
\]
We emphasize that, in the sum defining $\Lambda^i_{\bu}(v)$, the summands are independent.

By~\eqref{eq:SJAD}, we can write
\begin{equation}\label{eq:split_degrees}
\Lambda_\bu(v)\eqdist \sum_{i=0}^p\Lambda^i_\bu(v)-\Delta_\bu(v).
\end{equation}

Since the sum defining $\Lambda^i_\bu(v)$ takes into account only vertices of~$\rD_i$, it holds that $\Lambda^i_\bu(v)=\Lambda^i_\bu(r)$, where~$r$ is the element of~$\rA_i(\bu,v)$ closest to~$v$. Consequently,
\begin{equation}\label{boundDi}
\max_{v\in[n+1]} \big|\Lambda^i_\bu(v)\big| = \max_{r\in\rD_i} \big|\Lambda^i_\bu(r)\big|.
\end{equation}
The right-hand side of~\eqref{boundDi} involves $|\rD_i|<2^{i+1}$ quantities, which is what renders a union bound ``degree by degree'' possible.

\begin{lem}\label{lem:displ_at_scale_i}
For every $\eps>0$, there exists $K(\eps)$ such that, for $\bU\inu \cU^{\rc}_\bc$,
\begin{align*}
\p{\exists\, i\in[p-1],\ r\in\rD_i,\ \big|\Lambda^i_{\bU}(r)\big|\ge K(\eps)\,i^2\,2^{-i/4}\sqrt n}\le\eps.
\end{align*}
\end{lem}

\begin{proof}
Let $\Xi\colon \cU^{\rc}_{\bc} \to \cP^{\rc}_\bc$ denote the ``line-breaking construction'' bijection. Since~$\Xi$ is bijective, for $\bU \in _u \cU_{\bc}^{\rc}$, it holds that $\Pi\de\Xi(\bU)\inu \cP^{\rc}_\bc$. Let~$K_1$ be the constant given by Lemma~\ref{lem:bound_Ni} for~$\eps/3$, so that $\p{\cE^c}\le\eps/3$ where
\[
\cE\de\bigcap_{i=1}^{p-1} \big\{N_i < h_i\big\}, \qquad\text{ with }\qquad h_i\de K_1\,i^2\,2^{i/2},\quad 1\le i \le p-1.
\]
Since~$N_i$ bounds the number of vertices of~$\rD_i$ on any ancestral lineage, on~$\cE$, we have
\begin{equation}\label{eq:nb_terms}
|\rA_i(\bU,r)|\le h_i\qquad\text{for all } i\in [p-1],\ r\in\rD_i.
\end{equation}

\medskip
Fix~$\bu$ with $\Xi(\bu)\in\cE$. Under the uniform labeling, the variables~$\Delta_{\bu}(r')$ are independent, and distributed as $\Delta_{\bu}(r')\eqdist X_{c_{r'}}$ for some $c_{r'}\in[\lfloor n/2^{i+1}\rfloor+1,\lfloor n/2^i\rfloor]$ when $r'\in\rD_i$. By~\eqref{eq:nb_terms}, for $r\in\rD_i$, $\Lambda^i_{\bu}(r)$ is a sum of at most~$h_i$ such independent variables, so that Corollary~\ref{cor:Xc_upper_tail} gives an absolute constant $K_2>0$ such that
\[
\p{\big|\Lambda^i_{\bu}(r)\big|\ge x}\le 2\exp\bigg(-\frac{K_2\,2^i\,x^2}{h_i\,n}\bigg),\qquad\text{ for }x\ge 0.
\]
Writing $g(i)\de i^2\,2^{-i/4}\sqrt n$ and taking $K_3\de\sqrt{K_1/K_2}$ and $x=K_3\,g(i)$, we get
\[
\p{\big|\Lambda^i_{\bu}(r)\big|\ge K_3\,g(i)}\le 2\,e^{-i^2}.
\]

Since $|\rD_i| < 2^{i+1}$, for any positive integer~$i_0$, the expected number of pairs $(i,r)$ with $i\ge i_0$ and $r\in\rD_i$ not satisfying this bound is at most $\sum_{i\ge i_0}2^{i+2}\,e^{-i^2}$. Choose $i_0$ large enough so that this sum is at most~$\eps/3$. By Markov's inequality, conditionally on $\bU=\bu$ with $\Xi(\bu)\in\cE$, the probability that there exists $i_0\le i\le p-1$ and $r\in \rD_i$ such that $|\Lambda^i_{\bu}(r)|\ge K_3\,g(i)$ is at most~$\eps/3$.

\medskip
Now let $1\le i<i_0$ and $r'\in\rD_i$. Since $c_{r'}\le n/2^i\le n/2$ and $c\mapsto c\log(2n/c)$ is increasing on $(0,n/2]$,
\[
\sqrt{c_{r'}\log\Big(\frac{2n}{c_{r'}}\Big)}\le\sqrt{\frac n{2^i}\,\log(2^{i+1})}=(i+1)^{1/2}\,2^{-i/2}\sqrt{n}\le K_4\,g(i)
\]
for an absolute constant~$K_4$. Using this bound together with Proposition~\ref{prop:unif_bound_displ_degree} applied with~$\eps/3$, we deduce that there exists~$K_5$ such that, with probability at least $1-\eps/3$, it holds that $|\Delta_{\bu}(r')|\le K_5\,K_4\,g(i)$ for all $i<i_0$ and $r'\in\rD_i$. On this event, since $\Lambda^i_{\bu}(r)$ has at most $|\rD_i|<2^{i+1}\le2^{i_0}$ terms,
\[
\big|\Lambda^i_{\bu}(r)\big|\le 2^{i_0}\,K_5\,K_4\,g(i)\qquad\text{for all }i<i_0,\ r\in\rD_i.
\]

Combining the three previous bounds, we conclude that the probability of the event in question, with $K(\eps)\de\max\{K_3,\,2^{i_0}\,K_5\,K_4\}$, is at most $\eps/3+\eps/3+\eps/3=\eps$.
\end{proof}

\subsubsection{End of the proof and refined bound}\label{sec:improved_maxdeg}

The following lemma, together with Proposition~\ref{prop:diam_vs_maxdipl}, provides a proof of Theorem~\ref{thm:max_face_deg}. It also gives the upper bound of Theorem~\ref{thm:lambda_max_tree}, and so of Theorem~\ref{thm:diam_map} since $c_{\max}\le n$ and 
\[
(c_{\max}\,n)^{1/4}\log^2(2n/c_{\max}) \le \sqrt n \sup_{x\in(0,1)}x^{1/4}\log^2(2/x),
\]
where the maximum involved is finite.

\begin{lem}
For every $\eps>0$, there exists a constant $K(\eps)$ such that, for $(\bT,\Lambda)\inu\LT^{\rc}_\bc$,
\begin{align*}
\p{\Lmax(\bT,\Lambda)>K(\eps)\,(c_{\max}\,n)^{1/4}\log^2(2n/c_{\max})}\le\eps,
\qquad\text{where }c_{\max}\de\max_{v\in[n+1]}c_v.
\end{align*}
\end{lem}

\begin{proof}
First of all, note that $\lfloor n/2^{i+1}\rfloor+1\le c_{\max}$ implies $i+1>\log(n/c_{\max})$, so that~$\rD_i$ is empty for all $i <m\de\lfloor\log(n/c_{\max})\rfloor$.

Let $\bu\in \cU^{\rc}_{\bc}$ and let~$\Lambda_{\bu}$ be a uniform labeling of~$\bu$ defined as above. We use~\eqref{eq:split_degrees} and treat the sum by distinguishing three cases.
\begin{itemize}
	\item $i=0$. If~$\rD_0$ is nonempty, then $\rD_0=\{w\}$ for some $w\in [n+1]$. For any $v\in [n+1]$, it thus holds that $\rA_0(\bu,v)\subseteq\{w\}$, so that $|\Lambda^0_{\bu}(v)|\le |\Delta_{\bu}(w)|\le\max|\Delta_{\bu}(\cdot)|$.
	\item $i=p$. Since the vertices of~$\rD_p$ have exactly one child, $\Lambda^p_{\bu}\equiv 0$.
	\item $1\le i\le p-1$. We use~\eqref{boundDi} and the fact that $\rD_i=\varnothing$ for $i<m$.
\end{itemize}
All in all, we obtain the stochastic domination
\begin{equation}\label{eq:OEID}
\max_{v\in[n+1]}|\Lambda_{\bu}(v)|\preceq_{\mathrm{st}} 2\max_{v\in[n+1]}|\Delta_{\bu}(v)|+\sum_{i=\tilde{m}}^{p-1}\max_{r\in\rD_i}\big|\Lambda^i_{\bu}(r)\big|\,,
\end{equation}
where $\tilde{m}\de \max\{m,1\}$.

A simple study again of $c\mapsto c\log(2n/c)$ and Proposition~\ref{prop:unif_bound_displ_degree} applied to~$\eps/2$ provide a constant~$K_1(\eps)$ such that, with probability at least $1-\eps/2$, we have 
\[
\max_{v\in[n+1]} |\Delta_{\bu}(v)|\le K_1(\eps)\,(c_{\max}\,n)^{1/4}\log^2(2n/c_{\max}).
\]

By Lemma~\ref{lem:displ_at_scale_i} applied to~$\eps/2$, there exists~$K_2(\eps)$ such that, for $\bU\inu \cU^{\rc}_\bc$, with probability at least $1-\eps/2$, for all $1\le i\le p-1$, we have 
\[
\max_{r\in\rD_i}\big|\Lambda^i_{\bU}(r)\big|<K_2(\eps)\,i^2\,2^{-i/4}\sqrt n.
\]

Plugging these into~\eqref{eq:OEID}, we obtain that, for $\bU\inu \cU_\bc^{\rc}$, with probability at least $1-\eps$,
\[
\max_{v\in[n+1]}|\Lambda_{\bU}(v)|\le 2 K_1(\eps)\,(c_{\max}\,n)^{1/4}\log^2(2n/c_{\max})+K_2(\eps)\sqrt n\sum_{i\ge \tilde m}i^2\,2^{-i/4}.
\]
Using that $\sum_{i\ge \tilde m} i^2\,2^{-i/4}\le K_3\,\tilde m^2\,2^{-\tilde m/4}$ for an absolute constant~$K_3$ and treating separately whether $m=0$ or $m\ge 1$, we obtain a constant~$K(\eps)$ such that, for $\bU\inu \cU_\bc^{\rc}$, with probability at least $1-\eps$,
\[
\max_{v\in[n+1]}|\Lambda_{\bU}(v)|\le K(\eps)\,(c_{\max}\,n)^{1/4}\log^2(2n/c_{\max}).
\] 

Using~\eqref{eq:def_lambda_max}, and noting that $|\Lambda_{\bU}(v)|$ is the expected value of $|\Lambda_{\bT}(v)|$ conditional on $\unord(\bT)=\bU$, the same bound then holds for the random variable $\Lmax(\bT,\Lambda)$.
\end{proof}

\section{Concluding remarks}

\subsection{Further directions}

We list here several natural questions arising from our work.

\paragraph{Role of the maximum degree.} The bound in~\eqref{eq:max_deg} is optimal for linear $d_{\max}$, but it is a poly-logarithmic factor off for constant $d_{\max}$. Indeed, if one considers the degree statistics sequence with $d_c=0$ unless $c=d_{\max}$, it is straightforward to adapt the proof of the lower bound in Section~\ref{thm:lambda_max_tree} to show that the diameter of a random plane map with such degree statistics sequence is of order at least $(d_{\max}\,n)^{1/4}$.

\paragraph{Stochastic monotonicity.}
For two degree statistics sequences $\bd=(d_c)_{c\ge 1}$ and $\bd'=(d'_c)_{c\ge 1}$, we say that~$\bd'$ \emph{covers}~$\bd$ if there exist indices~$c_1$, $c_2$, $c_3\ge 2$ such that 
\[
c_1+c_2=c_3+1\qquad\text{ and }\qquad
	d'_c = d_c - \mathbf{1}_{c=c_1} - \mathbf{1}_{c=c_2} + \mathbf{1}_{c=c_3}.
\]
A map in~$\cM_{\bd'}$ thus has similar face distribution than a map in~$\cM_{\bd}$, with one more face of degree~$2c_3$ and one less face of degrees~$2c_1$ and~$2c_2$. (Note that if two faces of degrees~$2c_1$, $2c_2$ are adjacent in a map of~$\bM_{\bd}$, then removing the edge separating these faces gives a map in~$\bM_{\bd'}$ since the newly created face has degree $2c_1+2c_2-2=2c_3$.)

From this covering relation, we define a partial order~$\prec$ on degree statistics sequences: we set $\bd\prec\bd'$ if there exists a finite sequence $\bd=\bd_0$, $\bd_1$, \dots, $\bd_k=\bd'$ such that~$\bd_{i}$ covers $\bd_{i-1}$ for $1\le i \le k$. Does it hold that
\[\bd \prec \bd' \implies \diam(\bM_{\bd})\preceq_{\mathrm{st}}\diam(\bM_{\bd'}),\]
where $\bM_{\bd}\inu\cM_\bd$ and $\bM_{\bd'}\inu\cM_{\bd'}$? 
A positive answer, together with the known results on random trees and random quadrangulations, would give an alternative proof of Theorem~\ref{thm:diam_map}.

\paragraph{Power law distributions.}
In the case of Boltzmann stable maps, the upper bound obtained on the diameter is far from tight. It is easy to check that in such a map with $n$ edges, the maximum face-degree is of order $n^{1/\alpha}$. Therefore, $(d_{\max}n)^{1/4} \asymp n^{(\alpha+1)/4\alpha}$, which is much larger than $n^{1/2\alpha}$ for all $\alpha\in (1,2)$. It would be interesting to derive upper bounds of order $n^{1/2\alpha}$ for the diameter of random bipartite plane maps whose face-degree statistics are stochastically dominated by a power law of exponent~$\alpha$.

\paragraph{Diameter bounds for dual maps.}
For a degree statistics sequence $\bd=(d_c)_{c\ge 1}$, we also define~$\cM^\dag_\bd$ as the set of plane maps with $d_c$ vertices of degree~$2c$, for all $c\ge 1$. Maps in~$\cM^\dag_\bd$ thus have~$|\bd|$ vertices, $\|\bd\|$ edges, and $d_0+1$ faces. For a map $\m\in\cM_\bd$, its \emph{dual} is defined as the map constructed as follows. We add a new vertex inside each face of~$\m$ and we replace each edge of~$\m$ with an edge linking the two new vertices of the two incident faces (the new edge crosses the old one and no other edges). We have the equivalence:
\[\m\in\cM_\bd \iff \m^\dag \in \cM^\dag_\bd.\]
The geometry of dual maps is however very different from that of maps. We conjecture that an analogue of Theorem~\ref{thm:diam_map} holds in this setting.

\begin{conj}\label{conj:diam_dual}
Fix $\delta \in [0,1)$ and $\eps>0$. Then there exists~$K>0$ such that, for all $n\in\N$ and any degree statistics sequence $\bd\in\cD_n$ with $d_1 \le \delta\, n$, if $\bM^\dag\inu \cM^\dag_\bd$, then it holds that
\begin{align*}
\p{\diam(\bM^\dag) \le K n^{1/4}}			&>1-\eps\,.
\end{align*}
\end{conj}

In contrast to the original case, the diameter lower bound is actually~$1$, which is achieved by the dual maps of trees. It is known that the diameter of dual Boltzmann stable maps can be of order~$n^\beta$ for any $\beta\in (0,\frac14)$~\cite{BuCu17}. Here, degree-$2$ vertices of the dual map (that is, degree-$2$ faces of the original map) increase its diameter, so it is again necessary to assume that a positive proportion of vertices have degree~$4$ or more.

\paragraph{Product of diameters.}
Going one step further, we may study the interplay between the diameter of the original map and its dual counterpart. Given a suitable assumption on~$d_1$, we ask whether one can give tail bounds on the behavior of the product
\[\diam(\bM) \times \diam(\bM^\dag)\]
when $\bM\inu \cM_\bd$. (A related product, for random trees, was bounded in \cite{DoKh27}, answering a question from \cite{ABe19}.) Both in the case of random trees (one-face maps) and of random quadrangulations (all degree-4 faces), the product is of order $\sqrt{n}$.  In the case of Boltzman stable maps, the order of the diameter of the dual map is $n^{1-3/2\alpha}$ for $\alpha\in (3/2, 2)$~\cite{BuCu17}; and $\log(n)$ if $\alpha\in (1,3/2)$~\cite{Kam25}. Since the diameter of the original map is $n^{1/2\alpha}$, the product of diameters can be of order $n^{\beta}$ for  all $\beta\in (1/3,1/2)$. Is $\diam(\bM) \times \diam(\bM^\dag)$ always at most $\sqrt{n}$ with high probability, whenever a positive proportion of vertices have degree at least four?

\subsection{Acknowledgments of support and AI statement}

The second and third authors were supported in visiting the first author by the RandNET project, MSCA-RISE -- Marie Sk\l{}odowska-Curie Research and Innovation Staff Exchange Programme (RISE), Grant agreement 101007705.

\medskip
Additionally, research of the authors was supported by:
\begin{itemize}
	\item NSERC and by the Canada Research Chairs program for LAB;
	\item ANR-24-CE40-7809 \oldemph{Louccoum} and ANR-23-CE48-0018 \oldemph{CartesEtPlus} for JB;
	\item PID2023-147202NB-I00 funded by MICIU/AEI/10.13039/501100011033 for GP.
\end{itemize}

\medskip
Every aspect of the research and writing of this work was performed by humans. Generative AI was used solely for helping in the creation of some parts of tikz code in Figures~\ref{bijFF} to~\ref{fig:conditioning_Di}. The first author was not aware of this use of Generative AI when it occurred.

\bibliographystyle{alpha}
\bibliography{main}
\end{document}